\documentclass[a4paper,11pt, leqno]{amsart}
\usepackage[T1]{fontenc}
\usepackage{lmodern}
\usepackage{todonotes}
\usepackage{amssymb}
\usepackage{amsthm}
\usepackage{mathrsfs, amsfonts, amsmath}
\usepackage{xcolor}
\usepackage{graphicx}
\usepackage{tikz}
\usepackage{physics}
\usepackage[final]{pdfpages}
\usepackage{comment}
\usepackage{nicefrac}
\usetikzlibrary{arrows.meta}
\allowdisplaybreaks
\usepackage[alphabetic,initials,nobysame]{amsrefs}

\newcommand{\diam}{\operatorname{diam}}
\newcommand{\dist}{\operatorname{dist}}
\newcommand{\osc}{\operatorname{osc}}

\newcommand{\R}{{\mathbb R}}
\newcommand{\N}{{\mathbb N}}

\newcommand{\s}{{\mathbb S}}
\newcommand{\haus}{{\mathcal H}}

\newcommand{\modu}{\operatorname{mod}}

\newcommand{\hatc}{\hat{\mathbb{C}}}

\newcommand{\ccOmega}{\mathcal{C}(\Omega)}

\numberwithin{equation}{section} \theoremstyle{plain}
\newtheorem{theorem}{\textbf{THEOREM}}[section]
\newtheorem{lemma}[theorem]{\textsc{Lemma}}
\newtheorem{proposition}[theorem]{\textsc{Proposition}}
\newtheorem{corollary}[theorem]{\textsc{Corollary}}
\theoremstyle{definition}
\newtheorem{definition}[theorem]{\textsc{Definition}}
\theoremstyle{remark} \newtheorem{remark}[theorem]{Remark}
\def\charfn_#1{{\raise1.2pt\hbox{$\chi_{\kern-1pt\lower3pt\hbox{{$\scriptstyle#1$}}}$}}}
\def\leq{\leqslant }
\def\geq{\geqslant }

\def\d {\textnormal d}

\def\XXint#1#2#3{{\setbox0=\hbox{$#1{#2#3}{\int}$}
\vcenter{\hbox{$#2#3$}}\kern-.5\wd0}}

\def\le {\leqslant}
\def\ge {\geqslant}

\DeclareMathOperator{\capa}{cap}
\newcommand{\ds}{\, \mathrm{d}s}

\newcommand{\dA}{\, \mathrm{d}A}

\begin{document}

\title[Transboundary modulus for general exponents]{Transboundary modulus for general exponents I: potential function}

\author{Susanna Heikkilä}
\author{Abhishek Pandey}
\author{Kai Rajala}

\address{Department of Mathematics and Statistics, University of Jyväskylä,
P.O. Box 35, 40014 University of Jyväskylä, Finland}

\email{susanna.a.heikkila@jyu.fi}
\email{pandey.a.pandey@jyu.fi}
\email{kai.i.rajala@jyu.fi}

\date{\today}

\thanks{  The authors were supported by the Research Council of Finland, project \#360505. }
\maketitle

\begin{center}
 \vspace{.3cm}
    \textit{Dedicated to Tero Kilpeläinen.}
   \vspace{.3cm}
\end{center}

\begin{abstract}
We study the \emph{transboundary $(p,q)$-modulus} $\modu_{p,q}(\Gamma)$, introduced by Schramm when $p=q=2$, in the general setting $1<p,q<\infty$. Here, $\Gamma$ is a family of paths in the quotient space associated to a domain $\Omega \subset \mathbb C$, and $p,q$ are the exponents in the domain and the complementary component parts of the associated energy, respectively. 

Given an arbitrary domain $\Omega \subset \mathbb C$, we prove the existence of a unique minimizer $\rho_0$ of the modulus of paths that join opposite sides of the boundary $J \subset \Omega$ of a topological square, and of a \emph{$p$-harmonic potential function} $u$ for which $|\nabla u|=\rho_0$ in $\Omega$. Potential theoretic methods are used to prove continuity results at isolated complementary components. 

For general complementary components $a$ of \emph{countably connected domains}, we prove the \emph{oscillation identity} $\osc u(a)=\rho_0(a)$ for exponents $2 \leq p <\infty$ and $1<q \leq 2$, and exhibit its failure for general exponents. When the identity holds, $\modu_{p,q}$ coincides with the \emph{transboundary $(p,q)$-capacity}. 
In a follow-up article, we apply $u$ and a $p'$-harmonic conjugate function $v$ to extend \emph{Schramm's square uniformization theorem}.  
\end{abstract}


\section{Introduction}
\subsection{Background} 
This article is the first part of our study of the \emph{transboundary $(p,q)$-modulus} $\modu_{p,q}$; see Section \ref{sec:moddef} for the definition. The transboundary modulus $\modu_{2,2}$ is a conformal invariant first introduced by Schramm \cite{Sch95} to establish uniformization theorems for multiply connected subdomains of the Riemann sphere $\hatc$. Subsequently, variants of this modulus have become indispensable tools in geometric function theory and analysis in metric spaces, particularly in the construction of homeomorphisms with controlled distortion; see e.g. \cites{Bon11,BonMer13,EsmRaj24,HaLi23,LiRaj26,Mer12,Mer25,MerWil13,Nta26}. 

One of the contributions in \cite{Sch95} is a simplified proof of the \emph{He-Schramm theorem} \cite{HeSch93}, which solves \emph{Koebe's conjecture for countably connected domains}, using the transboundary modulus: every countably connected subdomain of $\hatc$ admits a conformal map onto a domain whose boundary  components are circles and points. A complete solution of Koebe's conjecture was recently announced in \cite{OpenAI26}; see also \cites{Bon16,EsmRaj24,KarNt26,KarNt26b,NtRa25,NtaYou20,Raj25a,Raj25b} for recent progress. 

An often cited preprint version of \cite{Sch95} also contains a \emph{potential theoretic proof} of the He-Schramm theorem which does not appear in the published version. It is based on a harmonic \emph{potential function} $u$ of a $\modu_{2,2}$-minimizer which together with a conjugate function $v$ yields a conformal homeomorphism whose image is a \emph{square domain}. The proof is difficult and contains several steps of independent interest.

The goal of our study is to introduce the transboundary $(p,q)$-modulus for general exponents $p$ and $q$ and establish its basic properties, with a particular emphasis on generalizing Schramm's square domain uniformization theorem and the associated oscillation identities as much as possible. Our work is motivated in part by the desire to gain a deeper understanding of the method and to explore potential applications in potential theory and other areas.

This article is concerned with the existence of a unique modulus minimizer $\rho_0$ and a $p$-harmonic \emph{potential function} $u$ of $\rho_0$ (Theorem \ref{thm:uexistence}), as well as the behavior of $u$ near boundary components (Theorems \ref{thm:uoscillation} and \ref{thm:example}). In a follow-up article \cite{HPR26}, we consider the construction of a $p'$-harmonic conjugate function, its properties and extensions of the square uniformization theorem. Next, we give precise definitions. 


\subsection{Transboundary $(p,q)$-modulus} \label{sec:moddef}
Let $\Omega \subset \mathbb C$ be a domain. We denote the set of connected components of $\hatc \setminus \Omega$ by $\mathcal{C}(\Omega)$ and let $\hat{\Omega}=\hatc \mathclose{}/\mathopen{} \sim $, where
\[
z_1\sim z_2 \text{ if either } z_1=z_2\in \Omega \text{ or } z_1,z_2\in a \text{ for some } a\in \mathcal{C}(\Omega). 
\] 
We denote the element of $\mathcal C(\Omega)$ that contains $\infty$ by $a_\infty$. Let $\pi_\Omega \colon \hatc \to \hat{\Omega}$ be the associated projection map. In what follows, we implicitly identify $z \in \Omega$ with $\pi_\Omega(z)$ and $a \in \mathcal{C}(\Omega)$ with $\pi_\Omega(a)$. 
By Moore's theorem \cite{Moore:theorem}, the quotient space $\hat \Omega$ is homeomorphic to $\hatc$.

We are interested in extremal problems on $\Omega$ that depend on the structure of $\mathcal{C}(\Omega)$. We now define the transboundary $(p,q)$-modulus. 

Consider a Borel function $\rho \colon \hat{\Omega} \to [0,\infty]$ and a path $\gamma \colon I \to \hat{\Omega}$ from an interval $I \subset \R$. Note that $\gamma^{-1}(\Omega)$ has countably many components $O_j \subset I$, $j\in J$. We denote $\gamma_j := \gamma|_{O_j}$ and 
\[
\int_\gamma \rho \ds := \sum_{j\in J} \int_{\gamma_j} \rho \ds, 
\]
where the integral is understood to be infinite if one of the paths $\gamma_j$ is not locally rectifiable. 

Let $\Gamma$ be a family of paths in $\hat{\Omega}$. A Borel function $\rho \colon \hat{\Omega} \to [0,\infty]$ is \emph{admissible} for $\Gamma$ if
$$
\hat \ell(\rho,\gamma) :=\int_\gamma \rho \ds + \sum_{a \in \mathcal{C}(\gamma)} \rho(a) \ge 1 \quad \text{for all } \gamma \in \Gamma;
$$
here $\mathcal{C}(\gamma)=\{a \in \mathcal{C}(\Omega): \, a \in |\gamma|\}$ and $|\gamma|$ is the image of $\gamma$. For $1<p,q<\infty$, the \emph{transboundary $(p,q)$-modulus} of $\Gamma$ with respect to $\Omega$ is 
\[
\modu_{p,q}(\Gamma) :=\inf_\rho \hat{E}_{p,q}(\rho,\hat \Omega), 
\]
where
\[
\hat{E}_{p,q}(\rho,\hat \Omega) = \int_\Omega \rho^p \dA + \sum_{a\in \ccOmega} \rho(a)^q
\]
and the infimum is over admissible functions $\rho$ for $\Gamma$. 


\subsection{Main results} 
Our results concern families of paths that join opposite sides of a topological square. However, our methods could also be used to establish corresponding results for path families connecting the boundary components of a \emph{condenser}, such as an annulus.

Let $\Omega$ be as in Section \ref{sec:moddef}, and $a_\infty$ be a topological square such that 
\begin{equation}
\label{eq:isolated}
a_\infty \text{ is isolated in } \mathcal{C}(\Omega), 
\text{ viewed as a subspace of }\hat \Omega. 
\end{equation} 
We denote $\partial a_\infty=:J=\xi_1\cup \xi_2\cup \xi_3\cup \xi_4\subset \mathbb C$, where the Jordan arcs $\xi_j$ overlap only at their  endpoints and are in cyclic order. We denote the relative interior of $\xi_j$ by $\xi'_j$. 

Fix $1<p < \infty$ and $1<q<\infty$, and let $\Gamma_1$ be the family of paths $\gamma:(t_0,t_1) \to \hat \Omega \setminus \{a_\infty\}$ that join $\xi'_1$ and $\xi'_3$ in the sense that 
$$
\lim_{t \to t_0^+} \gamma(t) \in \xi'_1 \quad \text{and} \quad \lim_{t \to t_1^-} \gamma(t) \in \xi'_3 \quad \text{exist in }\mathbb{C}. 
$$

We apply methods on the continuous $p$-modulus and the associated Sobo\-lev space theory (see \cite{HKST15}) to show that $\modu_{p,q}(\Gamma_1)$ admits an essentially unique \emph{weak minimizer} $\rho_0$; see Proposition \ref{prop:weakmini}. Our main results establish the existence, uniqueness, and basic properties of the \emph{$p$-harmonic potential function} of $\rho_0$. 

\begin{theorem} \label{thm:uexistence}
There  exists a unique $p$-harmonic function $u:\Omega \to [0,1]$, which has continuous extensions $u(z)=0$ for every $z \in \xi_1'$ and $u(z)=1$ for every $z \in \xi'_3$, such that
\begin{equation} \label{eq:gradient}
|\nabla u(z)|=\rho_0(z) \quad \text{for almost every } z \in \Omega.  
\end{equation}
\end{theorem}

It is natural to expect that a discrete version of \eqref{eq:gradient} also holds: the \emph{oscillation } $\osc u(a):=\limsup_{z\in \Omega, z \to a} u(z) - \liminf_{z\in \Omega, z \to a} u(z)$ of $u$ satisfies 
\begin{equation} \label{eq:osc}
\rho_0(a) = \osc u(a) \quad \text{for every } a \in \mathcal{C}(\Omega) \setminus \{a_\infty\}. 
\end{equation}

We show that \eqref{eq:osc} holds on finitely connected domains and, more importantly, on countably connected domains under restrictions on $p$ and $q$. 

\begin{theorem}\label{thm:uoscillation} 
Suppose that 
\begin{itemize} 
\item[(i)]$\mathcal{C}(\Omega)$ is countable, $2 \leq p < \infty$, and $1 < q  \leq 2$, or  
\item[(ii)] $\mathcal{C}(\Omega)$ is finite and $1<p,q<\infty$.  
\end{itemize} 
Then the oscillation identity \eqref{eq:osc} holds. 
\end{theorem} 

We demonstrate the sharpness of the assumptions in the first part of Theorem \ref{thm:uoscillation}. We first show that assumption $q \leq 2$ cannot be relaxed. 

\begin{theorem} \label{thm:example}
Let $1<p<\infty$ and $2<q<\infty$. There exists a domain $\Omega \subset \mathbb C$ for which $\mathcal{C}(\Omega)$ is countable and $\hatc \setminus a_\infty=(\nicefrac{-1}{2},\nicefrac{1}{2})^2$, such that if $\xi_1=\{\nicefrac{-1}{2}\}\times[\nicefrac{-1}{2},\nicefrac{1}{2}]$ and $\xi_3=\{\nicefrac{1}{2}\}\times[\nicefrac{-1}{2},\nicefrac{1}{2}]$, then 
\begin{itemize} 
\item[(i)]  $\rho_0(a_0)=0$, where $a_0:=[\nicefrac{-1}{4},\nicefrac{1}{4}] \times \{0\} \in \mathcal{C}(\Omega)$, and 
\item[(ii)] the function $u$ in Theorem \ref{thm:uexistence} is defined by $u(x+iy)=x+1/2$ for every $z \in \Omega$, and thus $\osc u(a_0)=1/2$.  
\end{itemize} 
In particular, the oscillation identity \eqref{eq:osc} is not valid at $a_0$. 
\end{theorem} 

Next, we show that assumption $p \geq 2$ cannot be relaxed in Theorem \ref{thm:uoscillation}.  

\begin{theorem}\label{thm:example-smallp}
Let $1<p<2$ and $1<q<\infty$. There exist $L>0$ and a domain
$\Omega\subset \mathbb C$ for which $\mathcal{C}(\Omega)$ is countable and $\hatc\setminus a_\infty=(-L,L)^2$, such that if $\xi_1=\{-L\}\times[-L,L]$ and $\xi_3=\{L\}\times[-L,L]$, then 
\begin{itemize}
\item[(i)] $\rho_0(a_0)=0$, where
$a_0:=\{0\}\in\mathcal{C}(\Omega)$, and
\item[(ii)] the function $u$ in Theorem~\ref{thm:uexistence}
satisfies $\osc u(a_0)\geq 1/2$.
\end{itemize}
In particular, the oscillation identity~\eqref{eq:osc}
is not valid at $a_0$.
\end{theorem}

From Theorems \ref{thm:uoscillation}, \ref{thm:example}, and \ref{thm:example-smallp} it follows that the oscillation identity \eqref{eq:osc} holds for all countably connected domains if and only if $1<q\leq2\leq p<\infty$. We do not know whether the countability assumption in Theorem \ref{thm:uoscillation} can be removed, even when $p=q=2$.   

Our main results are closely related to the transboundary \emph{$(p,q)$-capacity} $\capa_{p,q}(\xi_1,\xi_3;\Omega)$ that is defined by minimizing the energy  
$$
\int_\Omega |\nabla u|^p \, dA + 
\sum_{a \in \mathcal{C}(\Omega) \setminus \{a_\infty\}} \osc u(a)^q
$$
over all $W^{1,p}(\Omega)$-functions $u$ that satisfy boundary conditions similar to Theorem \ref{thm:uexistence}. Although $\capa_{p,q}(\xi_1,\xi_3;\Omega)$ and $\modu_{p,q}(\Gamma_1)$ may differ for uncountably connected  domains (see Remark \ref{rmk:uncountable}), Theorem \ref{thm:capacity} below shows that they coincide for countably connected domains $\Omega$ for which \eqref{eq:osc} holds, such as the domains in Theorem \ref{thm:uoscillation}. 


\subsection{Remarks and future work} \label{sec:future}

As mentioned above, versions of Theorems \ref{thm:uexistence}, \ref{thm:uoscillation}, and \ref{thm:capacity} are true for \emph{condensers} $\hatc \setminus (a_\infty \cup b_\infty)$, $\infty \in a_\infty$, under the assumption that $a_\infty$ and $b_\infty$ are isolated in $\mathcal C(\Omega)$, viewed as a subspace of $\hat \Omega$. In this case $u$ has boundary values $u=0$ in $\partial a_\infty$ and $u=1$ in $\partial b_\infty$. 

Our results are stated for topological squares in order to facilitate extensions of Schramm's \emph{square uniformization theorem} for conformal maps. In a follow up article \cite{HPR26}, we complement Theorem \ref{thm:uexistence} by constructing a $p'$-harmonic conjugate function $v$ which has constant extensions to $\xi_2'$ and $\xi_4'$, and satisfies the identity 
$$
|\nabla v(z)|=\rho_0(z)^{p-1} \quad \text{for almost every } z \in \Omega. 
$$
See \cite{AronssonLindqvist1988} for the existence of conjugate (or \emph{stream}) functions in simply connected domains. 
We use $v$ to establish the desired extension of the square uniformization theorem. Assuming that $\mathcal C(\Omega)$ is countable, we prove a version of Theorem \ref{thm:uexistence} for $v$ and show that if both $u$ and $v$ satisfy oscillation identities, then $f=(u,v)$ is a homeomorphism from $\Omega$ to a \emph{rectangular domain}. 

As a particular application, we establish \emph{duality} for $\Gamma_1$ and the dual family $\Gamma_2$ of paths that join $\xi_2$ and $\xi_4$, under suitable assumptions, in the following sense: 
\begin{equation} \label{eq:duality} 
\modu_{p,p}(\Gamma_1)^{1/p} \cdot \modu_{p',p'}(\Gamma_2)^{1/p'}=1. 
\end{equation}
The works of He-Schramm and Schramm mentioned above can be used to show that \eqref{eq:duality} holds for all countably connected domains when $p=q=2$. See \cite{Raj25c} and the references therein for related works. 

\medskip

\textbf{Acknowledgments:} We thank Tero Kilpeläinen and Toni Ikonen for fruitful discussions.


\section{Grötzsch problem for $\modu_{p,q}$}\label{sec:grötzsch}
In this section, we describe an important class of domains that illustrates the behavior of $\modu_{p,q}$. These are the countably connected rectangular domains that appear as images of the maps $f$ in Section \ref{sec:future}, and are \emph{$(p,q)$-extremal} in the sense that the $p$-harmonic potential function $u$ has the form  $u(x+iy)=x$. We fix $1<p,q<\infty$ and $s>0$, and denote 
$$
Q_s:=(0,1)\times (0,s), \quad \xi_1:=\{0\}\times [0,s], 
\quad \text{and} \quad \xi_3:=\{1\}\times [0,s]. 
$$

\begin{proposition}\label{prop:grötzsch}
  Let $\Omega \subset Q_s$ be a domain bounded by $\partial Q_s$ and a countable collection of pairwise disjoint rectangles (or points) $a_j \subset Q_s$ such that 
\begin{equation}\label{eq:extremal}
a_j=z_j+[0,w_j]\times [0,h_j], \quad \text{where} \quad w_j \geq 0 \quad \text{and} \quad h_j=\frac{q\,w^{q-1}_j} {p}. 
\end{equation}  
Assume also that $a_\infty$ is isolated as in \eqref{eq:isolated}. Then the function $\rho_0:\widehat \Omega \to [0,\infty]$ defined by
\begin{equation} \label{eq:grötzsch}
\rho_0(z)=1 \quad \text{when }z\in\Omega,\quad
\rho_0(a_j)=w_j,\quad \rho_0(a_\infty)=0,
\end{equation}
is an essentially unique minimizer for $\modu_{p,q}(\Gamma_1)$, and
\begin{equation}\label{eq:grotzsch-modulus}
M_1(p,q):=\modu_{p,q}(\Gamma_1)
=|\Omega|_2+\sum_jw_j^q
=s+\left(1-\frac qp\right)\sum_jw_j^q.
\end{equation}
Its associated potential function satisfies $u(x+iy)=x$.
In particular, $\Omega$ is $(p,q)$-extremal.
\end{proposition}

\begin{proof}
    Let $g:\widehat\Omega\to[0,\infty]$ be admissible for $\Gamma_1$. Admissibility applied to horizontal segments $I_t$, followed by integration in $0<t<s$, gives
\begin{equation}\label{eq:grotzsch-horizontal}
s\leq \int_\Omega g\,dA+\sum_jh_jg(a_j)=:I(g).
\end{equation}
Convexity gives the pointwise inequalities (here and below, $q':=q/(q-1)$)
\begin{equation}\label{eq:grotzsch-pointwise}
\begin{aligned}
g(z)^p&\geq pg(z)-(p-1),\\
g(a_j)^q&\geq ph_jg(a_j)
 -(q-1)\left(\frac{ph_j}{q}\right)^{q'}.
\end{aligned}
\end{equation}
The second inequality is the tangent inequality for $t^q$ at
$t=(ph_j/q)^{1/(q-1)}$. It is an equality precisely when
$g(a_j)=(ph_j/q)^{1/(q-1)}$. The first inequality is an equality precisely when $g(z)=1$. We obtain
\begin{equation}\label{eq:grotzsch-height-energy}
\widehat E_{p,q}(g,\widehat\Omega)
\geq pI(g)-(p-1)|\Omega|_2
 -(q-1)\left(\frac pq\right)^{q'}\sum_jh_j^{q'}.
\end{equation}
Consequently,
\begin{equation}\label{eq:grotzsch-height-bound}
M_1(p,q)\geq
ps-(p-1)|\Omega|_2
 -(q-1)\left(\frac pq\right)^{q'}\sum_jh_j^{q'}.
\end{equation}

We now use \eqref{eq:extremal}. Since the point components have zero area and $|a_j|_2=h_jw_j=(q/p)w_j^q$, we have
$$
|\Omega|_2+\frac qp\sum_jw_j^q=s.
$$
In particular, $\sum_jw_j^q<\infty$ and
$$
\left(\frac pq\right)^{q'}\sum_jh_j^{q'}=\sum_jw_j^q<\infty.
$$
It follows that
\begin{align*}
M_1(p,q)
&\geq ps-(p-1)|\Omega|_2-(q-1)\sum_jw_j^q\\
&=|\Omega|_2+\sum_jw_j^q.
\end{align*}
For the opposite inequality, let $\rho_0$ be the function defined in \eqref{eq:grötzsch}. Then for $\gamma\in\Gamma_1$, 
$$
1\leq \int_\gamma1\,ds+
 \sum_{a_j\in\mathcal C(\gamma)}w_j
=\widehat\ell(\rho_0,\gamma).
$$
Thus, $\rho_0$ is admissible for $\Gamma_1$ and
$$
\widehat E_{p,q}(\rho_0,\widehat\Omega)
=|\Omega|_2+\sum_jw_j^q.
$$
This proves \eqref{eq:grotzsch-modulus}. It is clear that the associated potential satisfies $u(x+iy)=x$; thus $\Omega$ is $(p,q)$-extremal. 
\end{proof}

All \emph{finitely connected} $(p,q)$-extremal rectangular subdomains of $Q_s$ must satisfy \eqref{eq:extremal}. 

\begin{proposition}\label{prop:grotzsch-converse}
Let $\Omega'\subset Q_s$ be a finitely connected domain
bounded by $\partial Q_s$ and rectangles  
$$
a_j=z_j+[0,w_j]\times[0,h_j], \quad w_j,h_j \geq 0. 
$$
If $\Omega'$ is $(p,q)$-extremal, then every boundary component
$a_j$ satisfies
\begin{equation} \label{eq:extremal2} 
h_j=\frac qp\,w_j^{q-1}.
\end{equation}
\end{proposition}

\begin{proof} 
    Since $u(x+iy)=x$, the oscillation identity (Theorem \ref{thm:uoscillation}) for finitely connected domains gives
$$
\rho_0(z)=1\quad\text{for a.e. }z\in\Omega',
\quad \rho_0(a_j)=\osc u(a_j)=w_j.
$$
If we denote $z_j=x_j+iy_j$, then 
$$a_j=z_j+[0,w_j]\times[0,h_j]
=[x_j,x_j+w_j]\times[y_j,y_j+h_j].$$ 

We fix $a_j$. Since $\Omega'$ is finitely connected, it is possible to choose a function $\chi\in C_c^\infty(Q_s)$ that equals $1$ near $a_j$ and $0$ near all other boundary components. We define 
\[
\phi(x,y):=\chi(x,y)(x-x_j),
\quad v_\varepsilon(x,y)=x+\varepsilon\phi(x,y).
\]
For small $\varepsilon \in (-1,1)$, the function
\begin{equation}\label{eq:admissible-metric-g_epsilon}
    g_\varepsilon(z):=|\nabla v_\varepsilon(z)|,\quad
g_\varepsilon(a_k):=\operatorname{osc}v_\varepsilon(a_k)
\end{equation}
is admissible for $\Gamma_1$ and satisfies $g_\varepsilon(a_j)=(1+\varepsilon)w_j$. Indeed, $v_{\varepsilon}=0$ on $\xi_1$ and $v_{\varepsilon}=1$ on $\xi_3$, and since $v_{\varepsilon}$ extends continuously on $\overline{Q_s}$, the fundamental theorem of calculus, triangle inequality and a telescoping argument give that for every simple curve $\gamma\in \Gamma_1$, $1\le \hat{\ell}(g_\varepsilon, \gamma)$. Moreover, 
$$
\int_{\Omega'}\partial_x\phi\,dA
=\int_{Q_s}\partial_x\phi\,dA-\int_{a_j}\partial_x\phi\,dA
=-w_jh_j.
$$
Here the first integral on the right vanishes because $\phi$ is
compactly supported, and $\partial_x\phi=1$ on $a_j$.
Since $g_0=\rho_0$, minimality gives
$$0=\left.\frac{d}{d\varepsilon}
 \widehat E_{p,q}(g_\varepsilon,\widehat{\Omega'})\right|_{\varepsilon=0}=p\int_{\Omega'}\partial_x\phi\,dA+qw_j^q=-pw_jh_j+qw_j^q.$$
Thus $h_j=(q/p)w_j^{q-1}$ if $w_j>0$. For a point component, $h_j=(q/p)w_j^{q-1}$ is immediate. We next show that a point component is the only possibility for $w_j=0$. 

Suppose that $a_j=\{x_j\}\times[y_j,y_j+h_j]$ with $h_j>0$. Choose $0\leq\psi\in C_c^\infty((y_j,y_j+h_j))$ with
$\max\psi=1$, extended by zero to $\mathbb R$, and
$\theta\in C_c^\infty(\mathbb R)$ with $\theta(0)=1$. Define
$$
\phi(x,y):=
\begin{cases}
\theta(x-x_j)\psi(y),&x>x_j,\\
-\theta(x-x_j)\psi(y),&x<x_j,\\
0,&x=x_j,
\end{cases}
\qquad (x,y)\in\Omega'.
$$
Since $a_j$ is isolated, we may choose the support of $\theta$
sufficiently small that
$$
\dist\left(
\operatorname{supp}\phi,\,
\partial Q_s\cup\bigcup_{k\ne j}a_k
\right)>0.
$$

For $v_\varepsilon(x,y)=x+\varepsilon\phi(x,y)$, define an admissible
function $g_\varepsilon$ as in \eqref{eq:admissible-metric-g_epsilon}. Then
$$
\osc v_\varepsilon(a_j)=2|\varepsilon|,
\quad
\osc v_\varepsilon(a_k)=w_k
\quad\text{for every }k\ne j.
$$
Consequently, as $\varepsilon\downarrow0$,
$$
\widehat E_{p,q}(g_\varepsilon,\widehat{\Omega'})
-\widehat E_{p,q}(\rho_0,\widehat{\Omega'})=-2p\varepsilon
  \int_{y_j}^{y_j+h_j}\psi(y)\,dy+(2\varepsilon)^q+o(\varepsilon).
$$
Since $q>1$ and $\int_{y_j}^{y_j+h_j}\psi(y)\,dy>0$,
there exists $\varepsilon_0>0$ such that
$$
\widehat E_{p,q}(g_\varepsilon,\widehat{\Omega'})
<
\widehat E_{p,q}(\rho_0,\widehat{\Omega'})
\quad\text{for every }0<\varepsilon<\varepsilon_0,
$$
contradicting the minimality of $\rho_0$. Hence $w_j=0$ implies $h_j=0$. The proof is complete. 
\end{proof}

\begin{remark}
Under the assumptions of Proposition \ref{prop:grotzsch-converse}, the lower bound \eqref{eq:grotzsch-height-bound} is sharp if and only if every $a_j$ satisfies \eqref{eq:extremal2}. Indeed, suppose that equality holds in
\eqref{eq:grotzsch-height-bound}. Applying \eqref{eq:grotzsch-horizontal} and
\eqref{eq:grotzsch-height-energy} to the weak minimizer $\rho_0$ gives 
$$
\rho_0=1\quad\text{a.e. in }\Omega,\quad
\rho_0(a_j)=\left(\frac{ph_j}{q}\right)^{1/(q-1)}.
$$
Then $u(x+iy)=x$, and the
oscillation identity (Theorem \ref{thm:uoscillation}) gives $\rho_0(a_j)=w_j$. Therefore
$h_j=(q/p)w_j^{q-1}$ for every $a_j$. Conversely, \eqref{eq:extremal} gives equality in \eqref{eq:grotzsch-height-bound} for the weak minimizer $\rho_0$. 
\end{remark}

It is a consequence of Schramm's square uniformization theorem that Proposition \ref{prop:grotzsch-converse} also holds for countably infinitely connected domains if $p=q=2$; note that then the rectangles $a_j$ in \eqref{eq:extremal2} are squares. On the other hand, (a translation of) the domain $\Omega$ in Theorem \ref{thm:example} shows that Proposition \ref{prop:grotzsch-converse} does not hold for all countably infinitely connected domains when $1<p<\infty$ and $2<q<\infty$.

\section{Existence of weak minimizers}

\subsection{Exceptional path families and weak admissibility} 
Let $\Omega \subset \mathbb C$ be a domain as in the introduction and let $1<p,q<\infty$. Note that $\mathcal{C}(\Omega)$ may be uncountable. 

We call a family of paths $\Gamma'$ in $\hat \Omega$ $(p,q)$-\emph{exceptional} if $\modu_{p,q}(\Gamma')=0$, and say that a property holds for \emph{$(p,q)$-almost every path} if the family of paths for which the property does not hold is $(p,q)$-\emph{exceptional}. 

A Borel function $\rho: \hat \Omega \to [0,\infty]$ is \emph{weakly $(p,q)$-admissible} for a path family $\Gamma$ if the admissibility criterion  
\[
\hat{\ell}(\rho,\gamma):=\int_\gamma \rho \ds + \sum_{a \in \mathcal{C}(\gamma)} \rho(a) \ge 1 
\]
holds for every $\gamma \in \Gamma \setminus \Gamma'$, where 
$\Gamma'$ is a $(p,q)$-exceptional path family; recall the notation 
$\mathcal{C}(\gamma)=\{a \in \mathcal{C}(\Omega): \, a \in |\gamma|\}$.  

We say that a Borel function $\rho_0:\hat \Omega \to [0,\infty]$ is a \emph{weak minimizer} of $\modu_{p,q}(\Gamma)$ if $\rho_0$ is weakly $(p,q)$-admissible for $\Gamma$ and 
$$
    \hat E_{p,q}(\rho_0,\hat \Omega):=\int_\Omega \rho_0^p \dA + \sum_{a\in \ccOmega} \rho_0(a)^q = \modu_{p,q}(\Gamma). 
$$ 
In this section, we establish the existence and uniqueness of weak minimizers of $\modu_{p,q}(\Gamma)$, with no restrictions on $\Omega$ or the exponents $1<p,q<\infty$. 

\begin{proposition} \label{prop:weakmini}
    Let $\Gamma$ be a family of paths in $\hat \Omega$, $1<p,q<\infty$, and $\modu_{p,q}(\Gamma)<\infty$.  
    \begin{enumerate}
    \item There exists a weak minimizer $\rho_0$ of $\modu_{p,q}(\Gamma)$.  
    \item If $\rho_0,\rho_1$ are a weak minimizers of $\modu_{p,q}(\Gamma)$, then $\rho_0(z)=\rho_1(z)$ for almost every $z \in \Omega$ and $\rho_0(a)=\rho_1(a)$ for every $a \in \mathcal{C}(\Omega)$. 
    \end{enumerate}
\end{proposition}

The proof of Proposition \ref{prop:weakmini} uses weak compactness, Mazur's lemma (\cite{HKST15}*{p.~19}), and the proof of Fuglede's lemma (\cite{Fug57}).

\begin{proof}[Proof of Proposition \ref{prop:weakmini}]
    Let $\rho_k \colon \hat \Omega \to [0,\infty]$ be a sequence of admissible functions for $\Gamma$ such that 
    $$\hat E_{p,q}(\rho_k,\hat \Omega)\to \modu_{p,q}(\Gamma). $$

\noindent \emph{Defining $\rho_0$}:
    We observe that $(\rho_k)_{k=1}^\infty$ is a bounded sequence in the reflexive Banach space $L^p(\Omega)\oplus \ell^q(\mathcal C(\Omega))$. Thus, after passing to a subsequence if necessary, $(\rho_k)$ converges weakly in $L^p(\Omega)\oplus \ell^q(\mathcal C(\Omega))$ to a Borel function $\rho_0:\hat \Omega \to [0,\infty]$. By Mazur's lemma, there are convex combinations $\tilde{\rho}_k=\sum_{j=k}^{m_k} c_{k,j}\rho_j$, with $c_{k,j}\ge 0$ and $\sum_{j=k}^{m_k} c_{k,j}=1$, such that $(\tilde{\rho}_k)$ converges to $\rho_0$ strongly in $L^p(\Omega)\oplus \ell^q(\mathcal C(\Omega))$. 
    
\noindent \emph{Weak admissibility of $\rho_0$}:
    After passing to another subsequence if necessary, we may assume that
    \begin{eqnarray*}
 \int_{\Omega} |\tilde{\rho}_k-\rho_0|^p \dA &\le& 2^{-(p+1)k} \quad \text{and } \\ 
 \sum_{a \in \mathcal C(\Omega)} |\tilde{\rho}_k(a)-\rho_0(a)|^q 
&\le& 2^{-(q+1)k} \quad \text{for every } k=1,2,\ldots.       
    \end{eqnarray*}
    
    Let $\Gamma_0^c$ be the family of paths $\gamma$ in $\hat \Omega$ for which the statement
    \begin{equation} \label{eq:tunky2} 
    \lim_{k\to \infty} \int_\gamma |\tilde{\rho}_k-\rho_0| \ds = 0
    \end{equation} 
    fails to hold, and let $\Gamma^c(k)$, $k=1,2,\ldots$, be the family of paths $\gamma$ in $\hat \Omega$ for which
    \[
    \int_\gamma |\tilde{\rho}_k-\rho_0| \ds > 2^{-k}.
    \]
    Then $\Gamma_0^c \subset \cup_{k=j}^\infty \Gamma^c(k)$ for each $j\ge 1$. On the other hand, $2^k|\tilde{\rho}_k-\rho_0|\chi_{\Omega}$ is admissible for $\Gamma(k)$ for each $k\ge 1$, and hence
    \[
    \modu_{p,q}(\Gamma^c(k)) \le \int_{\Omega} (2^k|\tilde{\rho}_k-\rho_0|)^p \dA \le 2^{pk-(p+1)k} = 2^{-k}.
    \]
    It is straightforward to check that $\modu_{p,q}$ is monotone and countably subadditive (see \cite{Fug57}*{Theorem 1}). Hence, it follows that
    \[
    \modu_{p,q}(\Gamma_0^c) \le \sum_{k=j}^\infty \modu_{p,q}(\Gamma^c(k)) \le \sum_{k=j}^\infty 2^{-k} = 2^{-j+1}
    \]
    for each $j\ge 1$, and thus $\modu_{p,q}(\Gamma_0^c)=0$. 

    Similarly, let $\Gamma_0^d$ be the family of paths $\gamma$ in $\hat \Omega$ for which the statement 
    \begin{equation} \label{eq:tunky3} 
    \lim_{k\to \infty} \sum_{\mathcal C(\gamma)} |\tilde{\rho}_k(a)-\rho_0(a)|= 0
    \end{equation} 
    fails to hold. A simple modification of the above argument then shows that $\modu_{p,q}(\Gamma_0^d)=0$. We set 
    $\Gamma_0:=\Gamma_0^c \cup \Gamma_0^d$.

    We now prove the weak $(p,q)$-admissibility of $\rho_0$ for $\Gamma$ by showing that $\hat \ell(\rho_0,\gamma) \geq 1$ for every $\gamma \in \Gamma \setminus \Gamma_0$. Indeed, 
    it follows from the admissibility of the functions $\rho_k$ for $\Gamma$ that 
    $\hat \ell(\tilde \rho_k,\gamma) \geq 1$ for $\gamma \in \Gamma$ and  every $k=1,2,\ldots$. 
    Combining with \eqref{eq:tunky2} and \eqref{eq:tunky3} yields the desired conclusion 
    \[
       \hat \ell(\rho_0,\gamma)= \lim_{k \to \infty} \hat \ell(\tilde \rho_k,\gamma) \geq 1 \quad \text{for every } \gamma \in \Gamma \setminus \Gamma_0. 
    \]
    
\noindent \emph{Minimality of $\rho_0$}:
    We have $\hat E_{p,q}(\rho_0,\hat \Omega) \geq \modu_{p,q}(\Gamma)$ since $\rho_0$ is weakly $(p,q)$-admissible for $\Gamma$. 
     On the other hand, the weak convergence of $(\rho_k)$ in $L^p(\Omega)\oplus \ell^q(\mathcal C(\Omega))$ shows that 
    \[ 
    \hat E_{p,q}(\rho_0,\hat \Omega) \leq \liminf_{k \to \infty} 
    \hat E_{p,q}(\rho_k,\hat \Omega)=\modu_{p,q}(\Gamma). 
    \]
    
\noindent \emph{Uniqueness of $\rho_0$}: Let $\rho_1$ be another weak minimizer of $\modu_{p,q}(\Gamma)$. Then $\rho:=(\rho_0+\rho_1)/2$ is weakly $(p,q)$-admissible for $\Gamma$, and the convexity of the functions $t \mapsto |t|^p$ and $s \mapsto |s|^q$ shows that 
    \[
   2\hat{E}_{p,q}(\rho,\hat \Omega) \leq \hat{E}_{p,q}(\rho_0,\hat \Omega)+\hat{E}_{p,q}(\rho_1,\hat \Omega) \leq 2\hat{E}_{p,q}(\rho,\hat \Omega); 
    \] 
    the last inequality holds since $\rho_0,\rho_1$ are weak minimizers of $\modu_{p,q}(\Gamma)$. Therefore, both inequalities are equalities, and the strict convexity of $t \mapsto |t|^p$ and $s \mapsto |s|^q$ proves that $\rho_0=\rho_1$ almost everywhere in $\Omega$ and everywhere in $\mathcal{C}(\Omega)$, as claimed.  
    \end{proof}

We will apply the following consequence of the above proof. 

\begin{corollary} \label{cor:curvesit} 
Suppose that $1<p,q<\infty$, $\modu_{p,q}(\Gamma)<\infty$, and $\rho_0$ is a weak minimizer of $\modu_{p,q}(\Gamma)$. There are a sequence of Borel functions $\rho_k:\hat \Omega \to [0,\infty]$ and a $(p,q)$-exceptional family $\Gamma_0$ of paths in $\hat \Omega$ with the following properties: 
\begin{itemize} 
\item[(i)] Each $\rho_k$, $k=1,2,\ldots$, is admissible for $\Gamma$. 
\item[(ii)] $\hat E_{p,q}(\rho_k,\hat \Omega)\to \modu_{p,q}(\Gamma)$. 
\item[(iii)] $\hat \ell(\rho_k,\gamma) \to \hat \ell(\rho_0,\gamma) <\infty$  
for every $\gamma \notin \Gamma_0$. 
\item[(iv)] If $\gamma$ has a subpath in $\Gamma_0$, then $\gamma \in \Gamma_0$. 
\item[(v)] $\rho_k|_{\Omega} \to \rho_0|_{\Omega}$ in $L^p(\Omega)$. 
\item[(vi)] $\rho_k|_{\mathcal{C}(\Omega)} \to \rho_0|_{\mathcal{C}(\Omega)}$ 
in $\ell^q(\mathcal{C}(\Omega))$. 
\end{itemize}
\end{corollary}

\section{Potential function $u$} \label{sec:potentialfunction}

In this section, we prove Theorem \ref{thm:uexistence}. We first prove the existence of a function $u$ with the claimed properties. From now on, 
$$ 
\rho_0 \text{ is a weak minimizer of }M_1(p,q):=\modu_{p,q}(\Gamma_1).  $$


\subsection{Definition of $u$} \label{sec:udefsec}

We first give an initial definition of $\tilde u\colon \Omega \to [0,1]$. We fix a sequence $\rho_k:\hat \Omega \to [0,\infty]$ that satisfies the properties of Corollary \ref{cor:curvesit}, and let 
\begin{equation} \label{eq:udef} 
\tilde u(z):=\min\{u^*(z),1\}, \quad \text{where} \quad 
u^*(z) := \inf_{\gamma_z \in \Gamma_z} \liminf_{k \to \infty} \hat \ell(\rho_k,\gamma_z),
\end{equation}
and $\Gamma_z$ is the family of subpaths $\gamma_z:(t_0,t_z] \to \hat \Omega$ of paths $\gamma : (t_0,t_1) \to \hat \Omega$ in $\Gamma_1$ for which $\gamma(t_z)=z$. In other words, $\Gamma_z$ is the collection of  paths $\gamma_z$ that join $\xi'_1$ and $z$ in $\hat \Omega \setminus \{a_\infty\}$. 

We now establish a regularity property for $\tilde u$ in terms of $\rho_0$. The next definition extends the notion of \emph{upper gradients} (see \cite{HKST15}*{Chapter 6.2}, \cite{Nta23}*{Definition 2.15}) to our setting.  

\begin{definition} \label{def:transuppergradient}
A Borel function $\hat g:\hat \Omega \to [0,\infty]$ is a \emph{transboundary upper gradient (TUG)} of a function $\phi:\Omega \to \mathbb{R}$ if  
\begin{equation} \label{eq:transuppergradient} 
|\phi(z)-\phi(w)| \leq \hat \ell(\hat g,\gamma_{z,w}) 
\end{equation} 
for every $z,w \in \Omega$ and every path $\gamma_{z,w}$ that connects $z$ and $w$ in $\hat \Omega$, and 
a \emph{$(p,q)$-weak TUG of $\phi$} if the family of paths $\gamma_{z,w}$ for which \eqref{eq:transuppergradient} does not hold is $(p,q)$-exceptional. 

Moreover, a Borel function $g:\Omega \to [0,\infty]$ is an \emph{upper gradient of $\phi$} if \eqref{eq:transuppergradient} holds for every $\gamma_{z,w}$ in $\Omega$, and a \emph{$p$-weak upper gradient of $\phi$} if the family of paths in $\Omega$ for which \eqref{eq:transuppergradient} does not hold is $(p,q)$-exceptional. 
\end{definition}
Note that if $\Gamma$ is a family of paths in $\Omega$, then $q$ is irrelevant in $\modu_{p,q}(\Gamma)$, hence the term $p$-weak upper gradient in Definition \ref{def:transuppergradient} is justified.

In what follows, $\Gamma_0$ is the exceptional path family in Corollary \ref{cor:curvesit}.  

\begin{lemma} \label{lem:urhotug}
    Every $\gamma_{z,w} \notin \Gamma_0$ satisfies \eqref{eq:transuppergradient} with $\hat g=\rho_0$ and $\phi=\tilde u$. 
    In particular, $\rho_0$ is a $(p,q)$-weak TUG of $\tilde u$. 
\end{lemma}

\begin{proof}
    We may assume that $\tilde u(z) < \tilde u(w)$. Fix $\varepsilon>0$, and let $\Gamma_{z}$ be as in \eqref{eq:udef}. There  exists $\gamma_z \in \Gamma_z$ such that 
    \begin{equation} \label{eq:kaakkax} 
    \liminf_{k \to \infty} \hat \ell(\rho_k,\gamma_z) \le \tilde u(z) + \varepsilon. 
    \end{equation}
    Combining \eqref{eq:kaakkax} with Corollary \ref{cor:curvesit} (iii) and the definition of $\tilde u$ yields 
    $$
    \tilde u(w)\leq \liminf_{k \to \infty} \hat \ell(\rho_k,\gamma_z \ast \gamma_{z,w}) \leq \tilde u(z) +\varepsilon+ \hat \ell(\rho_0,\gamma_{z,w}). 
    $$ 
    Letting $\varepsilon\to 0$ yields the claim.
\end{proof}

The class of functions $\phi \in L^p(\Omega)$ for which there exists a $p$-weak upper gradient $g$ in $L^p(\Omega)$ coincides with the class of $W^{1,p}(\Omega)$-functions. Moreover, $|\nabla \phi| \leq g$ almost everywhere in $\Omega$; see \cite{HKST15}*{Theorem 7.4.5}. Therefore, Lemma \ref{lem:urhotug} yields the following corollary.    

\begin{corollary} \label{cor:usobolev}
    The function $\rho_0|_\Omega$ is a $p$-weak upper gradient of $\tilde u$. In particular, $\tilde u \in W^{1,p}(\Omega)$ and $|\nabla \tilde u(z)| \leq \rho_0(z)$ for almost every $z \in \Omega$. 
\end{corollary}

Our next result gives the final definition of the potential function $u$ of $\rho_0$. Recall that $p$-harmonic functions are $C^{1,\alpha}$-smooth; see \cite{IwaMan89}. In particular, the classical gradient $\nabla u$ below is defined at every $z \in \Omega$. 

\begin{proposition} \label{prop:harm}
    There exists a continuous and $p$-harmonic $u \colon \Omega \to [0,1]$ that satisfies 
    \begin{equation} \label{eq:masat1} 
    u(z)=\tilde u(z) \quad \text{and} \quad |\nabla u(z)|=\rho_0(z) \quad \text{for almost every } z \in \Omega. 
    \end{equation}
\end{proposition}

\begin{proof}
    It suffices to prove the claim for every open disk 
    $D:=\mathbb{D}(z_0,r) \subset \Omega$. Since $\tilde u \in W^{1,p}(D)$, there exists (see \cite{HKM06}*{Theorem 3.17}) a continuous and $p$-harmonic function $u\in W^{1,p}(D)$ with the following properties:
    \begin{itemize}
        \item[(i)] $\tilde u - u \in W_0^{1,p}(D)$. 
        \item[(ii)] $u$ is the unique minimizer of $\int_{D} |\nabla \varphi|^p \dA$ for $\varphi \in W^{1,p}(D)$ with $\varphi-\tilde u|_{D}\in W_0^{1,p}(D)$. 
    \end{itemize}
    We will show that $\tilde u(z)=u(z)$ for almost every $z \in D$ by proving that the function $\rho: \hat \Omega \to [0,\infty]$,  
    \begin{eqnarray*} 
    \rho(a)= \left\{ \begin{array}{ll}
    |\nabla u(a)|, & a \in D, \\ 
    \rho_0(a), & a \notin D, 
    \end{array}
    \right. 
    \end{eqnarray*}
    is weakly $(p,q)$-admissible for $\Gamma_1$. We fix $\gamma \in \Gamma_1 \setminus \Gamma_0$. We may assume that the domain of $\gamma$ is $(0,1)$, $|\gamma'|$ is constant almost everywhere on $(0,1)\cap \gamma^{-1}(\Omega)$, 
    \begin{equation} \label{eq:assa} 
    |\gamma|\cap D \ne \emptyset, \quad \text{and} \quad \haus^1(|\gamma|\cap \partial D)=0; 
    \end{equation}
    note the family of paths $\gamma$ for which $\haus^1(|\gamma|\cap \partial D)>0$ is $(p,q)$-exceptional. 
    
    Furthermore, if $\psi\in W^{1,p}(\Omega)$ denotes the zero extension of $(\tilde u-u)|_{D}$, then we may enlarge the exceptional path family $\Gamma_0$ if necessary and assume that if $\tau$ is any subpath of $\gamma$ in $\Omega$ with endpoints $z$ and $w$, then 
    $$ 
    \psi(z)-\psi(w) \leq \int_\tau |\nabla \psi| \, ds <\infty. 
    $$
    
    Let $\varepsilon >0$. Since $\gamma^{-1}(\partial D)$ is a compact null set by \eqref{eq:assa}, there exists a finite partition $0=t_0<s_1<t_1<\ldots<s_m<t_m<s_{m+1}=1$ such that
    $$
    \gamma^{-1}(\partial D) \subset \cup_{k=1}^m [s_k,t_k] \subset \gamma^{-1}(\Omega)  \quad \text{and}\quad \sum_{k=1}^m (t_k-s_k) < \delta(\varepsilon), 
    $$ 
    where $\delta(\varepsilon)>0$ is to be determined later. By the definition of $\tilde u$ and Corollary \ref{cor:curvesit} (iii), the limits 
    $0=\lim_{t \to 0} \tilde u(\gamma(t))$ and $1=\lim_{t \to 1} \tilde u(\gamma(t))$ exist; we abuse notation and denote these by $\tilde u(\gamma(0))$ and $\tilde u(\gamma(1))$. Then 
    \begin{align*} 
        1&\le |\tilde u(\gamma(0))- \tilde u(\gamma(1))| \\
        &\le \sum_{k=0}^m |\tilde u(\gamma(t_k))-\tilde u(\gamma(s_{k+1}))| + \sum_{k=1}^m |\tilde u(\gamma(s_k))-\tilde u(\gamma(t_k))|=: S_1+S_2. 
    \end{align*}
    We estimate the sums separately. First, since $\hat \ell(\rho_0,\gamma)<\infty$ and $\tilde u$ is absolutely continuous on the subpaths of $\gamma$ that lie in $\Omega$, we can choose $\delta(\varepsilon)$ such that 
    \begin{equation} \label{eq:s2}
    S_2 \le \sum_{k=1}^m  \int_{\gamma|_{[s_k,t_k]}} \rho_0 \ds < \varepsilon. 
    \end{equation}
    
    For an element of $S_1$, either $\gamma((t_k,s_{k+1}))\subset \Omega \setminus D$, or $\gamma((t_k,s_{k+1}))\subset D$. In the first case, we have
    \[
        |\tilde u(\gamma(t_k))-\tilde u(\gamma(s_{k+1}))| \le \hat \ell(\rho_0,\gamma|_{[t_k,s_{k+1}]}) = \hat \ell(\rho,\gamma|_{[t_k,s_{k+1}]}), 
    \]
    and in the second case 
    \begin{align*}
        &|\tilde u(\gamma(t_k))- \tilde u(\gamma(s_{k+1}))| \\
            &\quad \le |\psi(\gamma(t_k))| + |u(\gamma(t_k))-u(\gamma(s_{k+1}))| + |\psi(\gamma(s_{k+1}))| \\
            &\quad \le \int_{\gamma|_{[s_k,t_k]}} |\nabla \psi| \ds + \int_{\gamma|_{[t_k,s_{k+1}]}} |\nabla u| \ds + \int_{\gamma|_{[s_{k+1},t_{k+1}]}} |\nabla \psi| \ds \\
            &\quad = \int_{\gamma|_{[s_k,t_k]}} |\nabla \psi| \ds + \int_{\gamma|_{[t_k,s_{k+1}]}} \rho \, ds + \int_{\gamma|_{[s_{k+1},t_{k+1}]}} |\nabla \psi| \ds.
    \end{align*}
    Combining the estimates shows that, after choosing $\delta(\varepsilon)$ to be smaller if necessary to guarantee the last inequality in \eqref{eq:s2}, we have 
    \begin{equation} \label{eq:s1}
    S_1 \leq \hat \ell(\rho,\gamma)+ 2 \sum_{k=1}^m \int_{\gamma|_{[s_k,t_k]}} |\nabla \psi| \, ds \leq  
    \hat \ell(\rho,\gamma)+\varepsilon.  
    \end{equation}
    Together, \eqref{eq:s2} and \eqref{eq:s1} yield 
    \[
    1\le \hat \ell(\rho,\gamma) + 2\varepsilon, 
    \]
    where $\varepsilon>0$ is arbitrary. This completes the proof of the weak $(p,q)$-admissibility of $\rho$.

    By the minimality of $\rho_0$, we have
    \[
       \hat E(\rho_0,\hat \Omega) \le \hat E(\rho,\hat \Omega), 
    \] 
    which together with Corollary \ref{cor:usobolev} implies  
    $$\int_{D} |\nabla \tilde u|^p \dA \le \int_{D} \rho_0^p \dA \le \int_{D} |\nabla u|^p \dA. 
    $$ Since $u$ is the unique minimizer of $p$-energy on $D$, it follows that $\tilde u(z)=u(z)$ and $|\nabla u(z)|=\rho_0(z)$ for almost every $z \in D$. The proof is complete. 
\end{proof}

In Section \ref{sec:xi1xi3}, we need the \emph{symmetric function} $u^\sharp:\Omega \to [0,1]$ of $u$. Let 
\begin{equation} \label{eq:usharpdef} 
\tilde u^\sharp(z):=\min\{u^{\sharp*}(z),1\}, \quad \text{where} \quad 
u^{\sharp*}(z) := \inf_{\lambda_z \in \Lambda_z} \limsup_{k \to \infty} \hat \ell(\rho_k,\lambda_z),
\end{equation}
and $\Lambda_z$ is the family of subpaths $\lambda_z:[t_z,t_1) \to \hat \Omega$ of paths $\gamma : (t_0,t_1) \to \hat \Omega$ in $\Gamma_1$ for which $\gamma(t_z)=z$. In other words, $\Lambda_z$ is the collection of  paths $\lambda_z$ that join $\xi'_3$ and $z$ in $\hat \Omega \setminus \{a_\infty\}$. 

The proofs of the above results on $u$ can be applied (replacing $\liminf$ with $\limsup$ appropriately) to establish the corresponding properties for $\tilde u^\sharp$. In particular, there is a $p$-harmonic function $u^\sharp$ such that 
\begin{equation} \label{eq:masat2}
u^\sharp(z)=\tilde u^\sharp(z) \quad \text{and} \quad 
|\nabla u^\sharp(z)|=\rho_0(z) \quad \text{for almost every } z \in \Omega. 
\end{equation}

The following corollary, which expands the $(p,q)$-exceptional path family $\Gamma_0$ in a useful way, is a direct consequence of \eqref{eq:masat1} and \eqref{eq:masat2}. 

\begin{corollary}\label{cor:gammau}
Let 
$$
E_u:=\{z \in \Omega: \, u(z)\neq\tilde u(z) \text{ or } 
u(z)^\sharp \neq\tilde u(z)^\sharp\} 
$$ 
and $\Gamma_u:=\Gamma_0 \cup \Gamma'_u$, where $\Gamma'_u$ is the family of paths $\gamma$ in $\hat \Omega$ for which $\haus^1(|\gamma| \cap E_u)>0$. Then $\modu_{p,q}(\Gamma_u)=0$.  
\end{corollary}


\subsection{Boundary values of $u$ on $\xi_1'$ and $\xi_3'$} \label{sec:xi1xi3}

The existence part of Theorem \ref{thm:uexistence} follows from Propositions \ref{prop:weakmini}, \ref{prop:harm}, and \ref{prop:boundary_continuity}. Recall that $\xi_j'$ is the relative interior of $\xi_j$. 

\begin{proposition} \label{prop:boundary_continuity} 
Let $(z_k)$ and $(w_k)$ be sequences in $\Omega$ such that 
$$ 
z_k \to z_0 \in \xi_1' \quad \text{and} \quad w_k \to w_0 \in \xi_3'. 
$$
Then $u(z_k)\to 0$ and $u(w_k)\to 1$. 
\end{proposition} 

The rest of this section is devoted to the proof of Proposition \ref{prop:boundary_continuity}. The proof is based on \emph{Maz'ya's estimate} (\cite{HKM06}*{Theorem 6.27}), the definitions of $u$ and $u^\sharp$, and the following identity.

\begin{lemma} \label{lem:symmetricfunction} 
We have $u(z)+u^\sharp(z)=1$ for every $z \in \Omega$. 
\end{lemma}

\begin{proof} 
The inequality $\tilde u(z) + \tilde u^\sharp(z) \geq 1$ follows from the definitions \eqref{eq:udef} of $\tilde u$ and \eqref{eq:usharpdef} of $\tilde u^\sharp$, and the admissibility for $\Gamma_1$ of the functions $\rho_k$. Since $u+u^\sharp$ is continuous and coincides with $\tilde u + \tilde u^\sharp$ almost everywhere by \eqref{eq:masat1} and \eqref{eq:masat2}, $u(z)+u^\sharp(z) \geq 1$ for every $z \in \Omega$.

It remains to prove the opposite inequality. We suppose towards a contradiction that there exist $z_0 \in \Omega$ and $\varepsilon>0$ for which $u(z_0)+u^\sharp(z_0)\geq 1+2\varepsilon$. By continuity, there exists $\delta>0$ such that $u(z)+u^\sharp(z) \geq 1+\varepsilon$ for every $z \in \mathbb{D}(z_0,\delta)$. 

Let $\Gamma_u$ be the $(p,q)$-exceptional path family in Corollary \ref{cor:gammau}. Then, if $\gamma \in \Gamma_1 \setminus \Gamma_u$ passes through $\mathbb{D}(z_0,\delta)$, it passes through some $z \in \mathbb{D}(z_0,\delta) \setminus E_u$. Corollary \ref{cor:curvesit} and the definitions of $\tilde u(z)$ and $\tilde u^\sharp(z)$ show that 
$$
1+\varepsilon \leq u(z)+u^\sharp(z) = \tilde u(z) + \tilde u^\sharp(z) \leq \lim_{k \to \infty} \hat \ell(\rho_k,\gamma) = \hat \ell(\rho_0,\gamma). 
$$
We conclude that the function $\rho:\hat \Omega \to [0,\infty]$, 
\begin{eqnarray*} 
    \rho(a)= \left\{ \begin{array}{ll}
    \frac{\rho_0(a)}{1+\varepsilon}, & a \in \mathbb{D}(z_0,\delta), \\ 
    \rho_0(a), & a \notin \mathbb{D}(z_0,\delta), 
    \end{array}
    \right. 
    \end{eqnarray*}
is weakly $(p,q)$-admissible for $\Gamma_1$. But $\rho_0=|\nabla u|$ 
is positive almost everywhere in $\mathbb{D}(z_0,\delta)$ since $u$ is $p$-harmonic; see \cite{IwaMan89}*{Section 2}. We conclude that $\hat E_{p,q}(\rho,\hat \Omega)<\hat E_{p,q}(\rho_0,\hat \Omega) = M_1(p,q)$, which is a contradiction. The proof is complete. 
\end{proof}

By Lemma \ref{lem:symmetricfunction}, Proposition \ref{prop:boundary_continuity} follows if we can show that $u$ and $u^\sharp$ extend continuously to zero functions at $\xi_1'$ and $\xi_3'$, respectively. Since the proofs for the two functions are identical, it suffices to consider $u$. 

We fix $z_0 \in \xi_1'$ and $r>0$ such that 
$$
\mathbb{D}(z_0,r)\cap J\subset \xi_1' \quad \text{and} \quad \mathbb{D}(z_0,r)\cap \hatc \setminus a_\infty \subset \Omega; 
$$ 
the last inclusion can be arranged since we assuming that $a_\infty$ is an isolated boundary component (see \eqref{eq:isolated}). 
We denote the connected component of $\mathbb{D}(z_0,r)\cap \Omega$ whose closure contains $z_0$ by $D$. Note that $D$ is simply connected. 

Let $\varphi\colon \mathbb{C} \to [0,\infty)$ be a Lipschitz function such that $\varphi \equiv 1$ on $\partial D \cap \Omega$ and $\varphi(z_0)=0$. Let $\varphi_h \in W^{1,p}(D)$ be the continuous and $p$-harmonic function such that $\varphi_h-\varphi \in W^{1,p}_0(D)$ (see \cite{HKM06}*{Theorem 3.17}). We claim that 
\begin{equation} \label{eq:major} 
u(z) \le \varphi_h(z) \quad \text{for every } z\in D.
\end{equation}
Since both $u$ and $\varphi_h$ are $p$-harmonic in $D$, \eqref{eq:major} follows from the comparison principle for $p$-harmonic functions (see \cite{HKM06}*{Lemma 3.18}) if we can show that 
\begin{equation} \label{eq:major2}
\min\{(\varphi_h-u)|_D,0\}\in W^{1,p}_0(D). 
\end{equation} 
To prove \eqref{eq:major2}, it suffices to show that for $p$-almost every rectifiable path $\gamma : [0,1) \to D$ for which $z_\gamma:=\lim_{t \to 1} \gamma(t) \in \partial D$, we have 
\begin{equation} \label{eq:major3}
\limsup_{t \to 1} u(\gamma(t))-\varphi_h(\gamma(t)) \leq 0; 
\end{equation} 
here we use the fact that the Sobolev space defined using upper gradients coincides with the classical Sobolev space $W^{1,p}$ (see the discussion before Corollary \ref{cor:usobolev} and \cite{HKST15}*{Theorem 7.4.5}). 

We prove \eqref{eq:major3} by using the following continuity result (see \cite{HKM06}*{Theorem 6.27}), which follows from \emph{Maz'ya's estimate}. 

\begin{lemma} \label{lem:Maz'ya} Suppose that $G \subset \mathbb{C}$ is a bounded domain such that $\mathbb{C} \setminus G$ is \emph{$p$-thick} at a point $z_0 \in \partial G$. If 
$\psi \in W^{1,p}(G) \cap C(\overline{\Omega})$ and if $h$ is the $p$-harmonic function in $G$ with $h-\psi \in W^{1,p}_0(G)$, then 
$$ 
\lim_{z \to z_0} h(z)=\psi(z_0). 
$$
\end{lemma}

We refrain from defining $p$-thickness here (see \cite{HKM06}*{Chapter 6.16} for the definition) and only note that the complement is $p$-thick for every $p>1$ at every point on a non-trivial connected boundary component. 

We apply Lemma \ref{lem:Maz'ya} with $\psi=\varphi$, $h=\varphi_h$, and 
$z_0=z_\gamma$, and conclude that $\varphi_h$ has a continuous extension to $\partial D$ with boundary values $\varphi$. In particular, 
\begin{eqnarray} \begin{aligned}
\lim_{t \to 1} \varphi_h(\gamma(t)) &=\varphi(z_\gamma)=1 \quad 
\text{if } z_\gamma \in \partial D \cap \Omega, \quad \text{and } \\ 
\lim_{t \to 1} \varphi_h(\gamma(t)) &=\varphi(z_\gamma) \geq 0 \quad 
\text{if } z_\gamma \in \partial D \cap \partial \Omega. 
\end{aligned} \label{eq:jiijuu}
\end{eqnarray}

We conclude that since $u \leq 1$ by definition, \eqref{eq:major3} holds for all those paths $\gamma$ for which $z_\gamma \in \partial D \cap \Omega$. On the other hand, the definition of $u$ and Corollary \ref{cor:curvesit} (iii)+(iv) show that if $\gamma \notin \Gamma_u$ (here $\Gamma_u$ is the exceptional set in Corollary \ref{cor:gammau}) is such that 
$z_\gamma \in \partial D \cap \partial \Omega$, then the limit 
$$ 
\lim_{t \to 1} u(\gamma(t)) =0
$$
exists. Therefore, \eqref{eq:major3} holds for every $\gamma \notin \Gamma_u$. We have proved \eqref{eq:major}. 

We fix points $z_k \in \Omega$ such that $z_k \to z_0$. By \eqref{eq:major} and \eqref{eq:jiijuu}, we have 
\[
    0 \le u(z_k) \le \varphi_h(z_k) \to \varphi(z_0) = 0, 
\] 
as desired. The proof of Proposition \ref{prop:boundary_continuity} is complete.

\subsection{Uniqueness of $u$} In this section, we complete the proof of Theorem \ref{thm:uexistence} by establishing the following proposition. 

\begin{proposition} \label{prop:uniquenessprop}
Let $\varphi:\Omega \to [0,1]$ be a $p$-harmonic function that has a continuous extension $\varphi(z)=0$ for every $z \in \xi_1'$, such that $|\nabla \varphi(z)|=\rho_0(z)$ for almost every $z \in \Omega$. Then $\varphi=u$, where $u$ is the function in Section \ref{sec:udefsec}. 
\end{proposition} 

The rest of this section is devoted to the proof of Proposition \ref{prop:uniquenessprop}. Recall the following unique continuation property of $p$-harmonic functions (see \cites{Alessandrini1987,BojarskiIwaniec1987,AronssonLindqvist1988,Manfredi1988}): if there is a non-empty subdomain $D \subset \Omega$ such that $u=\varphi$ on $D$, then $u=\varphi$ on $\Omega$. Our goal is to find such a domain $D$ near the boundary curve $\xi_1$. We first prove that $u$ cannot be arbitrarily small near $a \neq a_\infty$.  

\begin{lemma} \label{lem:markka}
There exists $m >0$ such that 
\begin{equation} \label{eq:sombdo}
\liminf_{z \in \Omega,z \to a} u(z) \geq 2m \quad \text{for every } a \in \mathcal C(\Omega) \setminus \{a_\infty\}.  
\end{equation}
\end{lemma}
\begin{proof} 
Suppose towards a contradiction that \eqref{eq:sombdo} is not true for any $2m=1/j$, $j=1,2,\ldots$. Since $a_\infty$ is isolated in $\mathcal C(\Omega)$, viewed as a subspace of $\hat \Omega$, there exist $a \in \mathcal {C} (\Omega)\setminus \{a_\infty\}$ and $z_j \in \Omega$ such that $\dist(a,z_j) \to 0$ and 
$u(z_j) <1/j$ for every $j=1,2,\ldots$. 

Let $A_a\subset \Omega$ be a closed non-degenerate topological annulus that separates $a$ and $\xi_1$ in $\mathbb C$. We lose no generality by assuming that $z_j$ and $a$ are in the same component of $\mathbb{C} \setminus A_a$ for every $j$. Then  there are points $w_j \subset A_a$ such that $u(w_j)<1/j$ for every $j=1,2,\ldots$. Indeed, by \eqref{eq:udef} and the assumption $u(z_j)<1/j$, there is a non-trivial curve $\eta$ in $A_a$ on which $\tilde u <1/j$. The Sobolev regularity of $\tilde u$ (Corollary \ref{cor:usobolev}) applied to short parallel segments passing through $\eta$, and Proposition \ref{prop:harm}, imply the existence of points $w_j$. 

A subsequence of $(w_j)$ converges to $w \in A_a \subset \Omega$ such that $u(w)=0$. This is a contradiction, since $u$ is strictly positive by the strong comparison principle \cite{Manfredi1988}*{Theorem 2}. 
\end{proof}

Next, we prove that $\varphi \leq u$ when $u$ is small.  

\begin{lemma} \label{lem:aitihei}
Let $0<m<1$ be a number that satisfies \eqref{eq:sombdo}. Then 
$$ 
\varphi(z) \leq u(z) \quad \text{for every } z \in U_m:=\{z \in \Omega: \, u(z)<m\}. 
$$
\end{lemma}

\begin{proof} 
Suppose towards a contradiction that there exists $z_0 \in U_m$ such that $\varphi(z_0) > u(z_0)$. Then there exists $\delta>0$ such that $\overline{\mathbb D}(z_0,\delta) \subset U_m$ and $\varphi(z) \geq u(w)$ for every $z,w \in \overline{\mathbb D}(z_0,\delta)$. 

Let $\gamma:(t_0,t_1) \to \hat \Omega$ be a path in $\Gamma_1 \setminus \Gamma_u$ such that $\gamma(t) \in \overline{\mathbb D}(z_0,\delta)$ for some $t_0<t<t_1$; here $\Gamma_u$ is the exceptional path family in Corollary \ref{cor:gammau}. We denote by $a$ and $b$, respectively, the smallest and the largest numbers such that 
$$\gamma(a),\gamma(b) \in \mathbb{S}(z_0,\delta). 
$$ 
We claim that if $\gamma_1$ is the restriction of $\gamma$ to $(t_0,a]$, then 
\begin{equation} \label{eq:nowko}
\hat \ell(\rho_0,\gamma_1) \geq u(\gamma(b)). 
\end{equation} 

Indeed, if $\gamma$ does not exit $\Omega$ then we can apply the fundamental theorem of calculus to $\varphi$ and $|\nabla \varphi|=\rho_0$. Since $\varphi$ is continuously $0$ in $\xi_1'$, we have $\varphi(\gamma_1(t)) \to 0$ as $t \to t_0$. Therefore,  
$$ 
\hat \ell(\rho_0,\gamma_1) =\int_{\gamma_1} \rho_0 \, ds \geq \varphi(\gamma(a)) \geq u(\gamma(b)). 
$$
If $\gamma$ exits $\Omega$, Lemmas \ref{lem:urhotug} and \ref{lem:markka}, Corollary \ref{cor:gammau}, and the extension $u=0$ at $\xi_1'$, give 
$$
\hat \ell(\rho_0,\gamma_1) \geq 2m \geq u(\gamma(b)). 
$$
We conclude that \eqref{eq:nowko} holds in both cases. 

Next, we apply Lemma \ref{lem:urhotug}, Corollary \ref{cor:gammau}, and the extension $u=1$ at $\xi_3'$ to show that 
\begin{equation} \label{eq:nowko2} 
\hat \ell(\rho,\gamma_2) \geq 1-u(\gamma(b)), 
\end{equation}
where $\gamma_2$ is the restriction of $\gamma$ to $[b,t_1)$. 
Combining \eqref{eq:nowko} and \eqref{eq:nowko2} shows that the function $\rho$, which is equal to $0$ in $\mathbb{D}(z_0,\delta)$ and $\rho_0$ elsewhere, is weakly $(p,q)$-admissible for $\Gamma_1$. Since $\rho_0>0$ almost everywhere on $\mathbb{D}(z_0,\delta)$, this contradicts the minimality of $\rho_0$ for $M_1(p,q)$. The proof is complete.  
\end{proof}

We fix $0<m<1$ that satisfies \eqref{eq:sombdo}. By Lemma \ref{lem:aitihei} and the strong comparison principle (see \cite{Manfredi1988}*{Theorem 2}), Proposition \ref{prop:uniquenessprop} follows if we can show that 
\begin{equation} \label{eq:Waino}
\text{there exists } z_\varphi \in U_m \text{ such that } \varphi(z_\varphi) \geq u(z_\varphi). 
\end{equation} 
We will prove \eqref{eq:Waino} by finding a \emph{gradient curve} of $\varphi$ starting at $\xi_1'$. 

We apply a conjugate function of $\varphi$. Note that $U_m$ is simply connected by the strong maximum principle and Lemma \ref{lem:markka}. By \cite{AronssonLindqvist1988}*{Theorems 4 and 5}, there exists $\psi:U_m \to \mathbb R$ with the following properties: 
\begin{enumerate}
    \item $\psi \in W^{1,p'}(U_m)$ is $p'$-harmonic, where $1/p+1/p'=1$. 
    \item $|\nabla \varphi(z)|^{p-2}\nabla \varphi(z)=(\partial_2\psi(z),-\partial_1\psi(z))$ for every $z \in U_m$. In particular, $|\nabla \psi(z)|=|\nabla \varphi(z)|^{p-1}$ for every $z \in U_m$. 
    \item $f:=(\varphi,\psi):U_m \to \mathbb C$ is locally invertible outside a countable set, and $J_f(z)=|\nabla \varphi(z)|^p$ for every $z \in U_m$. 
\end{enumerate}

\begin{lemma} \label{lem:psi} 
Suppose that $\xi \subset \xi_1'$ is a compact arc that contains at least two points. There exist $\tau>0$ and sequences $(z_j)$, $(w_j)$ in $U_m$ such that 
$\dist(z_j,\xi)+\dist(w_j,\xi)\to 0$ and 
$$ 
\limsup_{j \to \infty} \psi(z_j)-\psi(w_j)\geq \tau. 
$$
\end{lemma}

\begin{proof} 
Suppose towards a contradiction that there exists $C>0$ such that 
$\psi$ has a continuous extension $\psi(z)=C$ for every $z \in \xi$. 
We fix $z_0$ in the relative interior of $\xi$, and $r>0$ so small that the disk $B:=\mathbb D(z_0,r)$ does not intersect $\partial U_m \setminus \xi$. We lose no generality by assuming that $C=0$. 

Let $\varphi_0$ and $\psi_0$ be the zero extensions of $\varphi$ and $\psi$ in $B$, respectively. A contradiction follows from the unique continuation property if  
\begin{equation} \label{eq:hirnu} 
\varphi_0 \text{ is } p\text{-harmonic in } B.  
\end{equation}
To prove \eqref{eq:hirnu}, we first note that $\varphi_0 \in W^{1,p}(B)$ and $\psi_0 \in W^{1,p'}(B)$. Then every $\phi \in C^\infty_c(B)$ satisfies 
\begin{eqnarray*}
\int_B |\nabla \varphi_0|^{p-2}\nabla \varphi_0 \cdot \nabla \phi \, dA &=& \int_B \partial_2\psi_0 \partial_1 \phi-\partial_1 \psi_0\partial_2\phi \, dA \\
&=&\int_B \psi_0 (\partial_{12} \phi - \partial_{21} \phi) \, dA =0;  
\end{eqnarray*}
here the first equality follows from the conjugate function formula, and the second from integration by parts which is justified by the Sobolev regularity of $\psi_0$. We have shown that the distributional divergence of $|\nabla \varphi_0|^{p-2}\nabla \varphi_0$ equals $0$ in $B$, i.e., that $\varphi_0$ is $p$-harmonic in $B$. The proof is complete. 
\end{proof}

We fix a compact arc $\xi \subset \xi_1'$ containing at least two points. By Lemma \ref{lem:psi} there exist $\tau, \mu>0$ such that for every $j>0$ one can choose a curve $\zeta_j \subset U_m$ and $0<\alpha_j<\beta_j$ for which 
\begin{enumerate} 
\item $\dist(\zeta_j,\partial U_m \setminus \xi'_1) \geq \mu$,
\item $\varphi(z)<1/j$ for all $z \in \zeta_j$, and  
\item $(\alpha_j,\beta_j) \subset \psi(\zeta_j)$ and $\beta_j-\alpha_j \geq \tau$. 
\end{enumerate}
Fix $j>0$, $z_s \in \zeta_j$, and $0<t_s<1/j$, such that 
$$
f(z_s)=(\varphi(z_s),\psi(z_s))=(t_s,s), \quad \alpha_j <s < \beta_j. $$
Since $f$ is locally invertible outside a countable set of points, 
for almost every $s$ the path $\gamma_s(t)=(t,s)$, $0<t\leq t_s$, has a unique $f$-lifting $\tilde \gamma_s$ starting at $z_s$. Note that 
$$ 
|\tilde \gamma_s| \subset \varphi^{-1}(0,1/j). 
$$
We claim that when $j$ is large enough, at least one $\tilde \gamma_s$ ends at $\xi_1'$. Indeed, each $\tilde \gamma_s$ ends at $\partial U_m$. If every $\tilde \gamma_s$ ends at  $\partial U_m \setminus \xi_1'$, we have  
$\mathcal{H}^1(|\tilde \gamma_s|) \geq \mu$ for almost all $\alpha_j < s < \beta_j$. By the coarea formula (see Proposition \ref{prop:coarea}),  
$$ 
\mu \tau \leq \int_{\alpha_j}^{\beta_j} \mathcal{H}^1(|\tilde \gamma_s|) \, ds \leq \int_{\varphi^{-1}(0,1/j)} |\nabla \psi| \, dA \to 0 \quad \text{as } j \to \infty,  
$$
which is a contradiction. 

Let $\alpha_j<s<\beta_j$ be such that $\tilde \gamma_s$ is one of the $f$-liftings that end at $\xi_1'$, and denote its reverse path by $\beta$. Then $\beta$ is a \emph{gradient path} of $\varphi$. In particular, since $\varphi$ has a continuous extension $0$ in $\xi_1'$, we have 
$$ 
\varphi(\beta(t_s))=\int_{\beta} |\nabla \varphi| \, ds = \int_{\beta} \rho_0 \, ds. 
$$
On the other hand, since $u$ also has a continuous extension $0$ in  $\xi_1'$ and satisfies $|\nabla u|=\rho_0$, the fundamental theorem of calculus gives 
$$ 
u(\beta(t_s)) \leq \int_{\beta} \rho_0 \, ds =\varphi(\beta(t_s)). 
$$ 
We have proved the desired inequality \eqref{eq:Waino}. The proof of Proposition \ref{prop:uniquenessprop} is complete. 


\section{Oscillation of $u$ near boundary components} \label{sec:uoscillation}

In this section, we prove Theorem \ref{thm:uoscillation}, which we restate for convenience. 

\begin{theorem} \label{thm:uoscillation'}
Suppose that 
\begin{itemize} 
\item[(i)]$\mathcal{C}(\Omega)$ is countable and $2 \leq p < \infty$, $1 < q  \leq 2$, or 
\item[(ii)] $\mathcal{C}(\Omega)$ is finite and $1<p,q<\infty$.  
\end{itemize} 
Then 
\begin{equation} \label{eq:osc'}
\osc u(a)=\rho_0(a) \quad \text{for every } a \in \mathcal{C}(\Omega) \setminus \{a_\infty\}. 
\end{equation}  
\end{theorem} 

The rest of this section is devoted to the proof of Theorem \ref{thm:uoscillation'}. We first note that one of the two inequalities in \eqref{eq:osc'} holds without any assumptions on $\Omega$, $p$, or $q$.  

\begin{lemma}\label{lem:oscu-ge-rho_0(a)}
Suppose that $\Omega \subset \mathbb C$ is a domain as above ($\mathcal{C}(\Omega)$ may be uncountable), and $1<p,q <\infty$. Then 
$$
\rho_0(a) \leq \osc u(a) \quad \text{for every } a \in \mathcal{C}(\Omega) \setminus \{a_\infty\}. 
$$
\end{lemma} 
\begin{proof}
Suppose towards a contradiction that $\osc u(a)<\rho_0(a)$ for some $a \in \mathcal{C}(\Omega) \setminus \{a_\infty \}$. Let $\rho:=\rho_0$ except at $a$, and $\rho(a):=\osc u(a)$. Since 
$\hat E_{p,q}(\rho,\hat \Omega) < \hat E_{p,q}(\rho_0,\hat \Omega)$  
and $\rho_0$ is a weak minimizer of $M_1(p,q)$, a contradiction follows if we can show that $\rho$ is weakly $(p,q)$-admissible for $\Gamma_1$. 

We fix a path $\gamma:(t_0,t_1) \to \hat \Omega$ in $\Gamma_1 \setminus \Gamma_u$. We may assume that $\gamma(t_a)=a$ for some $t_0<t_a<t_1$. By the definition of $\Gamma_u$, we find sequences of points $t_0<s_l < t_a < s_l^\sharp < t_1$, $l=1,2,\ldots$, such that 
$s_l,s_l^\sharp \to t_a$ and such that, if we denote by $\gamma^-_l$ and 
$\gamma^+_l$ the restrictions of $\gamma$ to $(t_0,s_l)$ and $(s_l^\sharp,t_1)$, respectively, then 
$$ 
u(\gamma(s_l)) \leq \hat \ell(\rho,\gamma^-_l) \quad \text{and} \quad 
u^\sharp (\gamma(s^\sharp_l)) \leq \hat \ell(\rho,\gamma^+_l). 
$$

Thus, by Lemma \ref{lem:symmetricfunction}, and the triangle inequality, we have 
$$ 
1 \leq \limsup_{l \to \infty } \left(u(\gamma(s_l)) + 1-u(\gamma(s^\sharp_l))\right) +\osc u(a) \leq \hat \ell(\rho,\gamma), 
$$
as desired. The proof is complete. 
\end{proof}

We now prove the opposite inequality 
\begin{equation} \label{eq:hardineq}
\osc u(a) \leq \rho_0(a) \quad \text{for every } a \in \mathcal{C}(\Omega) \setminus \{a_\infty\}
\end{equation}
under the assumptions of Theorem \ref{thm:uoscillation'}. 
First, since $\mathcal{C}(\Omega)$ is countable and compact in $\hat{\Omega}$, it suffices to prove \eqref{eq:hardineq} for elements $a \in \mathcal{C}(\Omega)$ that have a good neighborhood in the following sense.    
\vskip10pt
\noindent {\bf We assume for the rest of Section \ref{sec:uoscillation}:} 
$a \in \mathcal{C}(\Omega)$ has an open neighborhood $G_a \subset \mathbb C$, whose boundary is a Jordan curve
$J_a \subset \Omega$, such that $\osc u(b)=\rho_0(b)$ for every
$b \in \mathcal{C}(\Omega)$ for which $b \subset G_a$ and $b \neq a$.
We denote the collection of such elements $b$ by $\mathcal{C}_a$, and $\hat{G}_a:=(G_a \cap \Omega) \cup \mathcal{C}_a \cup \{a\}$. 
\vskip10pt

The main difficulty in \eqref{eq:hardineq} is proving that the family $\Gamma_a$ of paths in $\hat \Omega$ that pass through $a$ has positive $\modu_{p,q}$-modulus. We postpone the proof of the following result until Section \ref{sec:nicelevelsets}, and note that the assumptions $2 \leq p < \infty$ and $1 < q \leq 2$ are important here if  $\Omega$ is infinitely connected. In what follows, we use notation 
$$
u^+(a):=\limsup_{z\in \Omega, z \to a} u(z), \quad 
u^-(a):=\liminf_{z\in \Omega, z \to a} u(z), \quad a \in \mathcal{C}(\Omega). 
$$

\begin{proposition} \label{prop:nicelevelsets} 
Suppose that $\osc u(a)>0$. For every $\varepsilon>0$ there are families $\Gamma^\varepsilon_a(-)$ and $\Gamma^\varepsilon_a(+)$ of injective paths $\gamma: [0,1] \to \hat{G}_a$ such that the following properties hold: 
\begin{itemize}
\item[(i)] $\modu_{p,q}(\Gamma^\varepsilon_a(-))>0$ and $\modu_{p,q}(\Gamma^\varepsilon_a(+))>0$, 
\item[(ii)] $\gamma(0) \in \Omega$ and $\gamma(1)=a$ for every $\gamma \in \Gamma^\varepsilon_a(-)$, 
\item[(iii)] $\gamma(0) =a$ and $\gamma(1)\in \Omega$ for every $\gamma \in \Gamma^\varepsilon_a(+)$, 
\item[(iv)] $u(\gamma(t)) \leq u^-(a)+\varepsilon$ for all $\gamma \in \Gamma^\varepsilon_a(-)$ and $t$ such that $\gamma(t) \in \Omega$, 
\item[(v)] $u(\gamma(t)) \geq u^+(a)-\varepsilon$ for all $\gamma \in \Gamma^\varepsilon_a(+)$ and $t$ such that $\gamma(t) \in \Omega$, 
\item[(vi)] $\hat \ell(\rho_0,\gamma)-\rho_0(a)<\varepsilon$ for every 
$\gamma \in \Gamma^\varepsilon_a(-) \cup \Gamma^\varepsilon_a(+)$. 
\end{itemize} 
\end{proposition}

We now show how \eqref{eq:hardineq} follows from Proposition \ref{prop:nicelevelsets}. We may assume that $\osc u(a) >0$. We fix $\varepsilon>0$ and paths 
$$
\gamma^- \in \Gamma^\varepsilon_a(-)\setminus \Gamma_u, \quad \gamma^+ \in \Gamma^\varepsilon_a(+) \setminus \Gamma_u. 
$$ 

By the definition of $\Gamma_u$, there are numbers $0<s_0,t_0<1$ such that 
$$
\tilde u(\gamma^-(s_0))=u(\gamma^-(s_0)) \in \Omega \quad \text{and} \quad 
\tilde u(\gamma^+(t_0))=u(\gamma^+(t_0)) \in \Omega, 
$$
and such that the corresponding identities hold for $u^\sharp$ and 
$\tilde u^\sharp$. Moreover, by the definitions of $\tilde u$ and $\tilde u^\sharp$, there are $0<s_1,t_1<1$ and paths 
\begin{eqnarray*}
& &\lambda^-:(0,s_1] \to \hat \Omega, \quad \lambda^-(s_1)=\gamma^-(s_0), \quad \text{and} \\ 
& & \lambda^+:[t_1,1) \to \hat \Omega, \quad \lambda^+(t_1)=\gamma^+(t_0), 
\end{eqnarray*}
such that 
 \begin{itemize} 
\item[(i)] $\lambda^-$ is a subpath of some $\lambda_1:(0,1) \to \Omega$ 
in $\Gamma_1$, 
\item[(ii)] $\lambda^+$ is a subpath of some $\lambda_2:(0,1) \to \Omega$ 
in $\Gamma_1$,
\item[(iii)] $\liminf_{k \to \infty} \hat \ell(\rho_k,\lambda^-) \leq u^-(a)+2\varepsilon$, and  
\item[(iv)] $\limsup_{k \to \infty} \hat \ell(\rho_k,\lambda^+) \leq 
1-u^+(a)+2\varepsilon$; 
\end{itemize} 
here the last inequality follows from the identity $u+u^\sharp=1$ (Lemma \ref{lem:symmetricfunction}). We define the concatenation of paths 
$$
\gamma^\star:= \lambda^- \ast \gamma^-|_{[s_1,1)}\ast \{a\} \ast \gamma^+|_{(0,t_1]} \ast \lambda^+. 
$$
Then $\gamma^\star \in \Gamma_1$. Since $\gamma^-,\gamma^+ \notin \Gamma_u$, we conclude from Corollary \ref{cor:curvesit} that 
\begin{eqnarray*}
1 & \leq& 
\liminf_{k\to \infty}\hat\ell(\rho_k,\gamma^\star)
\leq \liminf_{k \to \infty} \hat \ell(\rho_k,\lambda^-)
+ \limsup_{k \to \infty} \hat \ell(\rho_k,\lambda^+)\\
&+& \lim_{k \to \infty}\rho_k(a)
+\lim_{k \to \infty} \left( \hat\ell(\rho_k,\gamma^-) - \rho_k(a) \right)
+\lim_{k \to \infty} \left( \hat\ell(\rho_k,\gamma^+) - \rho_k(a) \right) \\
&\leq& u^-(a)+1-u^+(a)+4 \varepsilon +\rho_0(a)
+\left(\hat \ell(\rho_0,\gamma^-)+\hat \ell(\rho_0,\gamma^+)  
-2\rho_0(a)\right)\\ &\leq&  1-\osc u(a)+ \rho_0(a) +6 \varepsilon, 
\end{eqnarray*}  
which implies 
\begin{equation} \label{eq:threeepsilon}
\osc u(a)\leq \rho_0(a)+6 \varepsilon. 
\end{equation}
Since \eqref{eq:threeepsilon} holds for every $\varepsilon>0$, the desired inequality \eqref{eq:hardineq} follows. We have proved  that 
Theorem \ref{thm:uoscillation'} follows from Proposition \ref{prop:nicelevelsets}.


\subsection{Proof of Proposition \ref{prop:nicelevelsets}} \label{sec:nicelevelsets}
We start by introducing the basic tools needed to prove Proposition \ref{prop:nicelevelsets}, namely the \emph{transboundary coarea formula} and \emph{Zoretti's theorem} on the topology of plane continua.

First, let $G \subset \mathbb{C}$ be a domain, and $\phi \in W^{1,1}(G)$ be a continuous function. We denote the closure of the set $\pi_G(\phi^{-1}(t))$ in $\hat G$ by $J(\phi,t)$. We then have the following version of the coarea formula. 

\begin{proposition} \label{prop:coarea} 
Suppose that $\mathcal C(G)$ is countable, and let $g:\hat{G} \to [0,\infty)$ be a function whose restriction to $G$ is Lebesgue measurable. Then 
$$
\int_\mathbb{R}\int_{\phi^{-1}(t)} g \, d\mathcal{H}^1 + \sum_{\substack{a \in \mathcal{C}(G) \\ a \in J(\phi,t)}} g(a) \, dt
= \int_{G} g|\nabla \phi| \, dA + \sum_{a \in \mathcal{C}(G)} g(a) \osc \phi(a). 
$$
\end{proposition} 

\begin{proof} 
First, recall that 
\begin{equation} \label{eq:pirta1}
\int_\mathbb{R} \int_{\phi^{-1}(t)} g \, d\mathcal{H}^1 \, dt= \int_{G} g|\nabla \phi| \, dA 
\end{equation} 
by the classical coarea formula (see \cite{MSZ03}). Given $a \in \mathcal{C}(G)$, let $E_\phi(a):=\{t \in \mathbb{R}: a \in J(\phi,t)\}$. Note that $E_{\phi}(a)$ is an interval (or a point) by the continuity of $\phi$. It follows that $|E_\phi(a)|_1=\osc \phi(a)$ 
for every $a \in \mathcal{C}(G)$. Therefore, Fubini's theorem gives  
\begin{equation} \label{eq:pirta2} 
\int_\mathbb{R} \sum_{\substack{a \in \mathcal{C}(G) \\ a \in J(\phi,t)}} g(a) \, dt = \sum_{a \in \mathcal{C}(G)} g(a)|E_\phi(a)|_1=\sum_{a \in \mathcal{C}(G)} g(a) \osc \phi(a).     
\end{equation}
The proposition follows by combining \eqref{eq:pirta1} and \eqref{eq:pirta2}. 
\end{proof} 

We now state Zoretti's theorem; see \cite{Why42}*{Corollary 3.11}.  

\begin{proposition}\label{prop:zoretti}
Let $K\subset\mathbb{C}$ be compact, $K'$ a connected component of $K$, and $\varepsilon>0$. There exists a Jordan curve $\zeta \subset \mathbb{C}$ such that
\[
\zeta \cap K=\emptyset,
\]
$K'$ is contained in the bounded component of $\mathbb{C}\setminus \zeta$, and
\[
\operatorname{dist}(z,K')<\varepsilon
\qquad\text{for every }z\in \zeta.
\]
\end{proposition}

The following result of Semmes \cite{sem96}*{Proposition 15.1} allows us to construct rectifiable curves that connect points inside a given continuum. 

\begin{proposition} \label{prop:semmes} 
Let $X$ be a metric space, $K \subset X$ a continuum such that $\haus^1(K)<\infty$, and $x,y \in K$. There is an injective and rectifiable path $\gamma:[0,1] \to K$ such that $\gamma(0)=x$ and $\gamma(1)=y$.  
\end{proposition} 

We now have the tools to prove Proposition \ref{prop:nicelevelsets}. Let $0<\varepsilon< \osc u(a)/2$. We 
prove the existence of a path family $\Gamma_a^\varepsilon(-)$ with the desired properties and note that the existence of $\Gamma_a^\varepsilon(+)$ is proved using symmetrical arguments. 

We first assume that $\mathcal{C}(\Omega)$ is countable, $2 \leq p <\infty$, and $1 < q \leq 2$. 
\begin{lemma} \label{lem:sepus}
Let $u^-(a)<t < u^+(a)$. If a Jordan curve $\zeta \subset G_a \cap \Omega$  separates $a$ and $J_a$ in $\mathbb C$, then $\zeta \cap u^{-1}(t)\neq \emptyset$. 
\end{lemma} 
\begin{proof} 
Suppose towards a contradiction that $\zeta \cap u^{-1}(t)= \emptyset$. Then either $u<t$ or $u>t$ on $\zeta$; we may assume without 
loss of generality that $u<t$ on $\zeta$. It follows from the assumption on $t$ that if $G_\zeta$ is the bounded domain whose boundary is $\zeta$, then 
$G_\zeta \cap \Omega$ has a non-empty subdomain $U_t$ where $u>t$. Furthermore, it follows from the definition of $u$ that 
$\rho:=\rho_0 \chi_{\hat{\Omega} \setminus U_t}$ is weakly $(p,q)$-admissible for $\Gamma_1$ and has strictly smaller $(p,q)$-energy than 
$\rho_0$. Since $\rho_0$ is a weak minimizer of $M_1(p,q)$, we arrive at a contradiction. 
\end{proof} 

Lemma \ref{lem:sepus} and Zoretti's theorem (Proposition \ref{prop:zoretti}) give the following corollary. Recall that $J(u,t)$ is the closure of $\pi_\Omega(u^{-1}(t))$ in $\hat \Omega$.

\begin{corollary} \label{cor:zoretti}
Let $u^-(a)<t < u^+(a)$. Then the $a$-component $K(u,t)$ of $J(u,t)$ contains some $z_t \in \Omega$. 
\end{corollary} 

By the classical coarea formula, we have 
\begin{equation} \label{eq:smalllength} 
\mathcal{H}^1(K(u,t) \cap \Omega) < \infty \quad \text{for almost every } u^-(a)<t< u^-(a)+\varepsilon. 
\end{equation} 

We can equip $\hatc$ with a bounded and continuous weight $\omega \geq 0$ that vanishes exactly at $\hatc \setminus \Omega$, and consider the corresponding length metric $d_\omega$ in $\hat \Omega$. Then \eqref{eq:smalllength} implies that 
\begin{equation} \label{eq:smalllength2} 
\mathcal{H}_{d_\omega}^1(K(u,t)) < \infty \quad \text{for almost every } u^-(a)<t< u^-(a)+\varepsilon. 
\end{equation} 
By \eqref{eq:smalllength2} and Proposition \ref{prop:semmes}, for almost every $u^-(a)<t< u^-(a)+\varepsilon$ there exists an injective path $\sigma_t:[0,1] \to K(u,t)$ that starts at $z_t$ and ends at $a$; recall that $z_t$ is the point in Corollary \ref{cor:zoretti}.

We let $F\subset (u^-(a),u^-(a)+\varepsilon)$ be the set of full length for which such a $\sigma_t$ exists, and define 
$$ 
\Lambda_a^\varepsilon(-):=\{\sigma_t: t \in F\}.  
$$
We claim that 
\begin{equation} \label{eq:posmod} 
\modu_{p,q}(\Lambda_a^\varepsilon(-))>0.   
\end{equation}  

To prove \eqref{eq:posmod}, let $g$ be an admissible function for $\Lambda_a^\varepsilon(-)$. We may assume that $g=0$ 
outside $\hat G_a$ and that $g(a) \leq 1/2$. Integrating the inequality $1 \leq \hat \ell(g,\sigma_t)$ over $t \in F$, applying the transboundary coarea formula (Proposition \ref{prop:coarea}), and recalling the assumption $\osc u(b)= \rho_0(b)$ for all $b \in \mathcal{C}_a$, yields  
\begin{equation} \label{eq:kakku1}
\varepsilon/2 \leq \varepsilon(1-g(a)) \leq \int_F \hat \ell(g,\sigma_t) \, dt \leq \int_{\Omega} g \rho_0 \, dA + \sum_{b \in \mathcal{C}_a} g(b)\rho_0(b)=:I+S.  
\end{equation}

By Hölder's inequality, we have 
\begin{equation} \label{eq:kakku2} 
I \leq \Big(\int_\Omega \rho_0^p \, dA\Big)^{1/p} \Big(\int_\Omega g^{p/(p-1)} \, dA\Big)^{(p-1)/p}. 
\end{equation} 
Our assumption $p \geq 2$ implies that $p/(p-1) \leq p$. Thus, another application of Hölder's inequality, together with \eqref{eq:kakku2}, gives 
\begin{equation} \label{eq:kakku3} 
I \leq \Big(\int_\Omega \rho_0^p \, dA\Big)^{1/p}|\Omega|_2^{(p-2)/p} \Big(\int_\Omega g^{p} \, dA\Big)^{1/p}. 
\end{equation} 

To estimate $S$ we note that since we are after a uniform lower bound for $\hat E_{p,q}(g,\hat \Omega)$, we lose no generality by assuming that $g(b) \leq 1$ for every $b \in \mathcal{C}_a$. Therefore, 
since we assume that $1<q \leq 2$, we have  
\begin{equation}  \begin{aligned}
S &\leq \Big(\sum_{b \in \mathcal{C}_a} \rho_0(b)^q\Big)^{1/q} \Big(\sum_{b \in \mathcal{C}_a} g(b)^{q/(q-1)}\Big)^{(q-1)/q} \\ 
 & \leq 
 \Big(\sum_{b \in \mathcal{C}_a} \rho_0(b)^q\Big)^{1/q} \max_{b \in \mathcal{C}_a} g(b)^{2-q} \Big(\sum_{b \in \mathcal{C}_a} g(b)^{q}\Big)^{(q-1)/q} \\ 
 & \leq \Big(\sum_{b \in \mathcal{C}(\Omega)} \rho_0(b)^q\Big)^{1/q} \Big(\sum_{b \in \mathcal{C}(\Omega)} g(b)^{q}\Big)^{(q-1)/q}. 
\end{aligned} 
\label{eq:kakku4}
\end{equation} 
Since $\hat{E}_{p,q}(\rho_0,\hat \Omega)=M_1(p,q)<\infty$, combining \eqref{eq:kakku1}, 
\eqref{eq:kakku3}, and \eqref{eq:kakku4} shows that 
\begin{equation}
\label{eq:kakku5}    
\hat E_{p,q}(g,\hat \Omega) \geq C>0,  
\end{equation}
where $C$ depends only on $M_1(p,q)$, $|\Omega|_2$, $p$, $q$, $\varepsilon$. Since the estimate is true for all admissible functions $g$, \eqref{eq:posmod} follows from the definition of the $(p,q)$-modulus. 

We now modify $\Lambda_a^\varepsilon(-)$ to obtain a path family $\Gamma_a^\varepsilon(-)$ with the properties required in Proposition \ref{prop:nicelevelsets}. Let 
$$
F_0=\{t \in F: \, \hat \ell(\rho_0,\sigma_t)=\infty\}. 
$$
We claim that $|F_0|_1=0$. Assume towards a contradiction that $|F_0|_1>0$. We apply estimates \eqref{eq:kakku1}-\eqref{eq:kakku5} above, replacing $g$ with $\rho_0$ and integrating the identity $\hat \ell(\rho_0,\sigma_t)=\infty$ over $t \in F_0$, to conclude that $\hat E_{p,q}(\rho_0,\hat \Omega)=\infty$. This is a contradiction, so we indeed have $|F_0|_1=0$. 

It follows from the definition of $F_0$ that if $t \in F \setminus F_0$, then $\sigma_t$ has a subpath $\gamma_t$, which starts at some $w_t \in \Omega$ and also ends at $a$, such that 
\begin{equation} \label{eq:propertyvi}
\hat \ell(\rho_0,\gamma_t) - \rho_0(a) < \varepsilon. 
\end{equation} 
We define 
$$ 
\Gamma_a^\varepsilon(-):=\{\gamma_t: \, t \in F \setminus F_0\}.
$$
It remains to check that $\Gamma_a^\varepsilon(-)$ has the required properties (i),(ii),(iv), and (vi) in Proposition \ref{prop:nicelevelsets}. Property (i) follows by applying estimates \eqref{eq:kakku1}-\eqref{eq:kakku5} once more, this time with $F \setminus F_0$, and recalling that $|F_0|_1=0$. Properties (ii) and (iv), concerning the endpoints of the paths $\gamma_t$ and the values of $u$ at $\gamma_t$,  follow from the construction of $\gamma_t$. Property (vi) is \eqref{eq:propertyvi}. We have proved Proposition \ref{prop:nicelevelsets} in the countably connected case. 

We now assume that $\mathcal{C}(\Omega)$ is finite, and $1<p,q<\infty$. 
We may assume that $a$ is a non-trivial continuum, since otherwise $a$ is clearly a removable singularity of $u$ and $\osc u(a)=0$. 

\begin{lemma}\label{lem:finiteuu}
Suppose that $\diam(a)>0$. The family $\Gamma_\varepsilon$ of all the subpaths $\tau:=\gamma|_{(0,t_a]}$ of the 
paths $\gamma:(0,1) \to \hat \Omega$ in $\Gamma_1$ for which 
$\gamma(t_a)=a$ and $\hat \ell(\rho_0,\tau) -\rho_0(a)< u^-(a)+\varepsilon$ 
has positive $(p,q)$-modulus. 
\end{lemma}
\begin{proof} 
The proof is similar to the end of the proof of Proposition \ref{prop:boundary_continuity}. We therefore omit the details. Suppose towards a contradiction that $\Gamma_\varepsilon$ is $(p,q)$-exceptional. 
We fix a point $z_0 \in \partial a$ and a sequence of points $z_k \in \Omega$ that converge to $z_0$, so that $u(z_k)\to u^-(a)$. We can then choose a domain $U\subset \Omega$, that contains infinitely many of the points $z_k$, such that 
$z_0 \in \partial U$ and $\dist(z_0,\partial U \setminus a) >0$. 

We denote $m:=u^-(a)+\varepsilon$, and choose a Lipschitz function $\varphi:\mathbb{C} \to [0,m]$ such that $\varphi(z_0)=m$ and $\varphi(z)=0$ for all $z \in \partial U \setminus a$. Let $\varphi_h$ be the function that is $p$-harmonic in $U$, such that $\varphi_h-\varphi \in W^{1,p}_0(U)$. Since $\modu_{p,q}(\Gamma_\varepsilon)=0$, one can show, as in the proof of Proposition \ref{prop:boundary_continuity} that  
$$ 
\min \{(u-\varphi_h)|_U,0\} \in W^{1,p}_0(U), 
$$
and argue similarly using the comparison lemma (\cite{HKM06}*{Lemma 3.18}), and 
Maz'ya's estimate (\cite{HKM06}*{Theorem 6.27}), to show that 
\begin{enumerate}
\item $u(z) \geq \varphi_h(z)$ for every $z \in U$, and 
\item $\varphi_h$ has a continuous boundary value $m$ at $z_0$. 
\end{enumerate} 
The two properties combined show that if $z'_l$ is a sequence of 
points in $U$ such that $z'_l \to z_0$, then 
\begin{equation} \label{eq:markka} 
\liminf_{l \to \infty} u(z'_l) \geq m. 
\end{equation}
Since $m>u^-(a)$, \eqref{eq:markka} contradicts our choices of the sequence $(z_k)$ and the domain $U$. 
\end{proof}

It follows from Lemma \ref{lem:finiteuu} that there are paths $\tau \in \Gamma_\varepsilon \setminus \Gamma_u$ for which $u(\tau(t))< u^-(a)+\varepsilon$ for every 
$0<t<t_a$. Moreover, we can choose subpaths $\tau^-:=\tau|_{[s_a,t_a]}$ 
for which 
$$
\hat \ell(\rho_0,\tau^-)-\rho_0(a)<\varepsilon \quad \text{and} \quad 
|\tau^-| \setminus \Omega = \{a\}. 
$$
Therefore, the path family 
$$
\Gamma_a^\varepsilon(-):=\{\tau^-: \, \tau \in \Gamma_\varepsilon \setminus \Gamma_u\}  
$$
has all the required properties. The proof of Proposition \ref{prop:nicelevelsets} is complete. 

The above proof of the finitely connected case of Theorem \ref{thm:uoscillation} also proves the following generalization. Let $\mathcal C_I(\Omega)$ be the collection of isolated elements of $\mathcal C(\Omega)$, viewed as a subspace of $\hat \Omega$. 

\begin{theorem} \label{thm:isolated}
Suppose that $\mathcal{C}(\Omega)$ is countable or uncountable, and $1<p,q<\infty$. The oscillation estimate \eqref{eq:osc} holds for every $a \in \mathcal C_I(\Omega)$.  
\end{theorem}

\subsection{Modulus and capacity} \label{sec:capacity}
Given $\Omega \subset \mathbb C$ as above and $1<p,q<\infty$, we define the transboundary \emph{$(p,q)$-capacity} 
\begin{equation} \begin{aligned}
\capa_{p,q}(\xi_1,\xi_3;\Omega)&:= \inf \hat E_{p,q}(|\nabla u|,\hat \Omega), \quad \text{where } \\ 
\hat E_{p,q}(|\nabla u|,\hat \Omega)&:= \int_{\Omega} |\nabla u|^p \, dA + \sum_{a \in \mathcal{C}(\Omega) \setminus \{a_\infty\}} \osc u(a)^q,  
\end{aligned}
\label{eq:capa}
\end{equation}
and the infimum is over the collection $X_{p,q}(\xi_1,\xi_3;\Omega)$ of those $u \in W^{1,p}(\Omega)$ for which $u|_{\xi_1'}=0$ and $u|_{\xi_3'}=1$ in the following sense: 
\begin{itemize} 
\item[(i)] Every $z \in \xi_1'$ has an open neighborhood $U_z$ such that the zero extension $u^0: \mathbb C \to [0,1]$ of $u$ satisfies $u^0 \in W^{1,p}(U_z)$. 
\item[(ii)] Every $z \in \xi_3'$ has an open neighborhood $V_z$ such that the zero extension $u^{1}:\mathbb C \to [0,1]$ of $1-u$ satisfies $u^{1} \in W^{1,p}(V_z)$. 
\end{itemize}

We can apply our results to prove the following properties of the transboundary $(p,q)$-capacity. 

\begin{theorem}\label{thm:capacity} 
Suppose that $\mathcal{C}(\Omega)$ is countable and $1 < p,q < \infty$. Then 
\begin{equation}\label{eq:capamoduhalf}
M_1(p,q) \leq \capa_{p,q}(\xi_1,\xi_3;\Omega). 
\end{equation} 
Moreover, if the $p$-harmonic function $u$ in Theorem \ref{thm:uexistence} satisfies the oscillation identity \eqref{eq:osc}, then $u \in X_{p,q}(\xi_1,\xi_3;\Omega)$ and 
\begin{equation}\label{eq:capamodu}
\capa_{p,q}(\xi_1,\xi_3;\Omega)=\hat E_{p,q}(|\nabla u|,\hat \Omega)=M_1(p,q). 
\end{equation}
\end{theorem}

Combining Theorems \ref{thm:uoscillation} and \ref{thm:capacity} yields the following corollary. 

\begin{corollary} \label{cor:juusto}
Suppose that $\mathcal{C}(\Omega)$ is countable and $1<p,q<\infty$ satisfy the assumptions of Theorem \ref{thm:uoscillation}. Then \eqref{eq:capamodu} is true. 
\end{corollary}

\begin{proof}[Proof of Theorem \ref{thm:capacity}]
We first prove \eqref{eq:capamoduhalf}. Let $(u_k)$, $u_k \in X_{p,q}(\xi_1,\xi_3;\Omega)$, be a minimizing sequence for $\capa_{p,q}(\xi_1,\xi_3;\Omega)$, and let $\rho_k:\hat{\Omega} \to [0,\infty]$ equal $|\nabla u_k|$ on $\Omega$, $\osc u_k$ on $\mathcal{C}(\Omega)\setminus \{a_\infty\}$, and $0$ on $a_\infty$. We claim that each $\rho_k$ is weakly $\modu_{p,q}$-admissible for $\Gamma_1$. 

Indeed, let $\gamma:(0,1) \to \hat \Omega$ be in $\Gamma_1$, and recall that the limits 
$$
\gamma(0):=\lim_{t \to 0^+ }\gamma(t) \quad \text{and} \quad 
\gamma(1):=\lim_{t \to 1^- }\gamma(t)
$$
exist in $\mathbb C$; they lie in $\xi'_1$ and $\xi'_3$, respectively. We lose no generality by assuming that $\gamma$ is injective (recall Proposition \ref{prop:semmes}). 

The set $\mathcal{C}(\gamma)=\{a \in \mathcal{C}(\Omega): \, a \in |\gamma|\}$ 
is countable and compact. Therefore, given $\varepsilon>0$, we find points 
$$
0=s_0<t_0<s_1<t_1 < \cdots <s_n< t_n=1, 
$$
such that 
\begin{enumerate}
\item $\gamma([s_m,t_m]) \subset \Omega \cup \gamma(0) \cup \gamma(1)$ for every $m=0,1,2,\ldots,n$, and 
\item for every $m=1,2,\ldots,n$ there is $a_m \in \mathcal{C}(\gamma)$ such that 
$$ 
|u_k(\gamma(s_m))-u_k(\gamma(t_{m-1}))| \leq \osc u_k(a_m)+ 2^{-m-1}\varepsilon. 
$$
\end{enumerate}
By removing a path family $\Gamma_0^k$ of zero $(p,q)$-modulus from $\Gamma_1$ if necessary, we may assume that $u_k$ has limits 
$$ 
0=\lim_{t \to 0} u_k(\gamma(t)) \quad \text{and} \quad 1=\lim_{t \to 1} u_k(\gamma(t)). 
$$ 
We abuse notation and denote these by $u_k(\gamma(0))$ and $u_k(\gamma(1))$. 
Combining the definitions of $t_m$ and $s_m$ with the fundamental theorem of calculus, we have 
\begin{eqnarray*}
1 &\leq& \sum_{m=0}^n |u_k(\gamma(t_m))-u_k(\gamma(s_m))| + 
\sum_{m=1}^n |u_k(\gamma(s_m))-u_k(\gamma(t_{m-1}))| \\
&\leq& \sum_{m=0}^n \int_{\gamma|_{[s_m,t_m]}} \rho_k \, ds + 
\sum_{m=1}^n \osc u(a_m) + \varepsilon \leq \hat \ell(\rho_k,\gamma) + \varepsilon. 
\end{eqnarray*}
The weak admissibility of $\rho_k$ follows by letting $\varepsilon \to 0$. 

By repeating the arguments in the proof of Proposition \ref{prop:weakmini}, we find that a sequence of convex combinations of the functions $\rho_k$ converges to a weakly $\modu_{p,q}$-admissible function $\rho$ for which 
$$
M_1(p,q) \leq \hat E_{p,q}(\rho,\hat \Omega)=\lim_{k \to \infty} \hat E_{p,q}(|\nabla u_k|,\hat \Omega)=\capa_{p,q}(\xi_1,\xi_3;\Omega); 
$$ 
here $\hat E_{p,q}(|\nabla u_k|,\hat \Omega)$ is the energy in \eqref{eq:capa}. The inequality \eqref{eq:capamoduhalf} follows. 

We now assume that the oscillation identity \eqref{eq:osc}, i.e., $\osc u(a)=\rho_0(a)$ for every $a \in \mathcal{C}(\Omega) \setminus \{a_\infty\}$, holds for the function $u$ in Theorem \ref{thm:uexistence}. Then $|\nabla u(z)|=\rho_0(z)$ for almost every $z \in \Omega$ and $u$ has the correct boundary values by Theorem \ref{thm:uexistence}, so that $u \in X_{p,q}(\xi_1,\xi_3;\Omega)$. Therefore,  
$$
\capa_{p,q}(\xi_1,\xi_3;\Omega) \leq \hat E_{p,q}(|\nabla u|,\hat \Omega)=\hat E_{p,q}(\rho_0,\hat \Omega)=M_1(p,q).  
$$
Combining with \eqref{eq:capamoduhalf} shows that all inequalities above are equalities. We have proved that \eqref{eq:capamodu} holds and that $u$ is a minimizer for $\capa_{p,q}(\xi_1,\xi_3;\Omega)$.  
\end{proof}

\begin{remark} \label{rmk:uncountable}
If $\Omega$ is the countably connected domain constructed in Section \ref{sec:bad} to prove Theorem \ref{thm:example} for $2<p=q<\infty$, then one can show that $\capa_{p,q}(\xi_1,\xi_3;\Omega)=M_1(p,q)$   but the oscillation identity \eqref{eq:osc} fails and there is no minimizer for $\capa_{p,p}(\xi_1,\xi_3;\Omega)$. 
It follows that claim $\capa_{p,q}(\xi_1,\xi_3;\Omega)=\hat E_{p,q}(|\nabla u|)$ in Theorem \ref{thm:capacity} is not true in $\Omega$.

When $\mathcal{C}(\Omega)$ is uncountable, the first claim \eqref{eq:capamoduhalf} in Theorem \ref{thm:capacity} can fail even when $p=q=2$. Indeed, if $C \subset (0,1)^2$ is a positive area Cantor set, $\Omega:=(0,1)^2\setminus C$, and $\xi_1,\xi_3$ are the vertical sides of $[0,1]^2$, then 
the function $u(x+iy)=x$ satisfies $u \in X_{2,2}(\xi_1,\xi_3;\Omega)$ and thus $\capa_{2,2}(\xi_1,\xi_3;\Omega)<1$. On the other hand, an argument involving Fubini's theorem, applied to horizontal segments, and Hölder's inequality shows that $M_1(p,q)>1$. 
\end{remark}


\section{Oscillation of $u$: Counterexample for $1<p<\infty$, $2<q<\infty$} \label{sec:bad}
In this section, we prove Theorem \ref{thm:example}, which we restate for convenience. Recall that $a_\infty$ is the unbounded component of $\hatc \setminus \Omega$. 
\begin{theorem} \label{thm:kuusto}
Let $1<p<\infty$ and $2<q<\infty$. There exists a domain $\Omega \subset \mathbb C$ for which $\mathcal{C}(\Omega)$ is countable, $\hatc \setminus a_\infty=(\nicefrac{-1}{2},\nicefrac{1}{2})^2$, 
$$
\xi_1=\{\nicefrac{-1}{2}\}\times [\nicefrac{-1}{2},\nicefrac{1}{2}], 
\quad \text{and} \quad 
\xi_3=\{\nicefrac{1}{2}\}\times [\nicefrac{-1}{2},\nicefrac{1}{2}], 
$$
such that 
\begin{itemize} 
\item[(i)]  $\rho_0(a_0)=0$, where $a_0:=[\nicefrac{-1}{4},\nicefrac{1}{4}] \times \{0\} \in \mathcal{C}(\Omega)$, and 
\item[(ii)] the function $u$ in Theorem \ref{thm:uexistence} is defined by $u(x+iy)=x+1/2$ for every $z \in \Omega$, and thus $\osc u(a_0)=1/2$. 
\end{itemize} 
In particular, the oscillation identity \eqref{eq:osc} is not valid at $a_0$. 
\end{theorem} 

The rest of this section is devoted to the proof of Theorem \ref{thm:kuusto}. 


\subsection{Proof of Theorem \ref{thm:kuusto}: Construction of $\Omega$} 
Let $Q:=(\nicefrac{-1}{2},\nicefrac{1}{2})^2$ and $J:=\partial Q$, and 
let $\xi_1,\xi_3 \subset J$ be the vertical segments.  
Moreover, let $a_0:=[\nicefrac{-1}{4},\nicefrac{1}{4}] \times\{0\}$ and 
$a_\infty :=\hatc \setminus Q$. We will surround $a_0$ with ``chains`` $\mathcal{C}_n$, $n \geq 1$, each consisting of rectangles of roughly the same size. For convenience we write $c=q/p$.

First, we fix $n_0=n_0(p,q) \in \mathbb{N}$, and for $n=1,2,\ldots$ let  
$$
m_n:=\left\lceil(n+n_0)^{q/2} \right\rceil, \quad  
d_n:=\frac{1}{4m_n}, \quad \tau_n:=\sum_{k=n}^\infty d_k, \quad \text{and} \quad \sigma_n:=c\sum_{k=n}^\infty d_k^{q-1}.  
$$
Recall that $1<p<\infty$ and $2<q<\infty$. Choose $n_0=n_0(p,q)$ sufficiently large that, for every
$n=1,2,\ldots$,
\begin{equation}\label{eq:Nn}
\tau_n\leq\frac{1}{100}
\quad\text{and}\quad
\sigma_n\leq\frac{c\,d_n^{q-2}}{100},
\end{equation}
and
\begin{equation}\label{eq:Sn}
\frac{\sigma_{n+1}}{c\,d_n^{q-1}}\geq1
\quad\text{and}\quad
c\,d_n^{q-1}\leq\frac{d_n}{2}.
\end{equation}
With this choice of $n_0$, define
$$
M_n:=m_n+\left\lceil \frac{10\tau_n}{d_n} \right\rceil, \quad 
N_n:=\left\lceil\frac{\sigma_{n+1}}{c\,d_n^{q-1}}\right\rceil, \quad 
\text{and} \quad 
D_n:=\left(\frac{\sigma_{n+1}}{cN_n}\right)^{1/(q-1)}.  
$$
These parameters satisfy, for every $n=1,2,\ldots$,
\begin{align}\label{eq:Mn1}
N_n &\leq M_n < 2 m_n, \quad D_n \leq d_n \leq 2 D_n, \quad \text{and } \\
M_{n+1}d_{n+1} & \leq M_nd_n-D_n.
\label{eq:Mn2}
\end{align} 
We use the above parameters to define the rectangles in the ``chains'' $\mathcal{C}_n$; see the following figure.

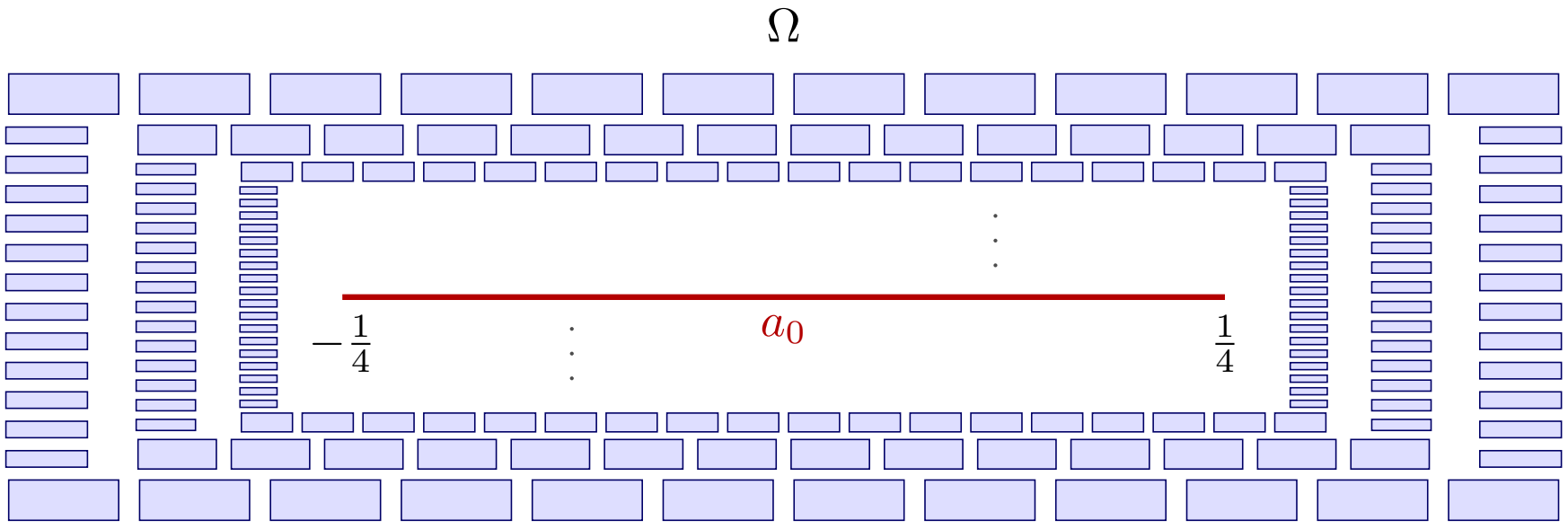
\begin{tikzpicture}[
    x=13cm, y=13cm, font=\small,
    hole/.style={draw=blue!40!black,fill=blue!13,line width=0.3pt}
]

\foreach \L/\M/\U/\V/\D/\N in {
    .445/6/.130/.100/.055/6,
    .370/7/.100/.078/.040/7,
    .310/9/.078/.064/.025/9
}{
    \pgfmathsetmacro{\d}{\L/\M}
    \pgfmathsetmacro{\H}{\U-\V}
    \pgfmathsetmacro{\s}{\V/\N}
    \foreach \sx in {-1,1}{
        \foreach \sy in {-1,1}{
            \begin{scope}[xscale=\sx,yscale=\sy]
                \foreach \j in {1,...,\M}{
                    \path[hole]
                        ({(\j-1)*\d+.08*\d},{\V+.12*\H})
                        rectangle
                        ({\j*\d-.08*\d},{\U-.12*\H});
                }
                \foreach \j in {1,...,\N}{
                    \path[hole]
                        ({\L-\D+.08*\D},{(\j-1)*\s+.22*\s})
                        rectangle
                        ({\L-.08*\D},{\j*\s-.22*\s});
                }
            \end{scope}
        }
    }
}

\draw[red!70!black,very thick] (-.25,0) -- (.25,0);
\node[below,text=red!70!black] at (0,0) {$a_0$};
\node[below] at (-.25,0) {$-\tfrac14$};
\node[below] at (.25,0) {$\tfrac14$};
\foreach \t in {.018,.032,.046}{
    \fill[black!70] (.12,\t) circle[radius=.4pt];
    \fill[black!70] (-.12,-\t) circle[radius=.4pt];
}
\node at (0,.154) {$\Omega$};
\end{tikzpicture}

Given $1 \leq m \leq M_n$, let 
\begin{eqnarray*}
a'_{m,n}&:=&[(m-1)d_n,md_n]\times [\sigma_{n+1},\sigma_n] \quad \text{and} \\ 
a_{m,n}&:=&[(m-1)d_n+\varepsilon_n,md_n-\varepsilon_n]\times [\sigma_{n+1}+\hat{\varepsilon}_n,\sigma_n-\hat{\varepsilon}_n] \subset a'_{m,n}, 
\end{eqnarray*}
where 
\begin{equation} \label{eq:hatepsilon}
\hat{\varepsilon}_n:=\frac{c}{2}\Big( d_n^{q-1}-(d_n-2\varepsilon_n)^{q-1} \Big), 
\end{equation}
and $0<\varepsilon_n<d_n/2$ is chosen sufficiently small such that   
\begin{equation} \label{eq:anarrow}
\frac{M_n \cdot |a'_{m,n} \setminus a_{m,n}|_2}{(c\,d_n^{q-1})^p} \leq \frac{1}{n^{2}}. 
\end{equation} 
Note that \eqref{eq:hatepsilon} is set up so that the height $h(a_{m,n})$ and width $w(a_{m,n})$ satisfy 
\begin{equation} \label{eq:aheightwidth}
h(a_{m,n})= c\,w(a_{m,n})^{q-1}. 
\end{equation}

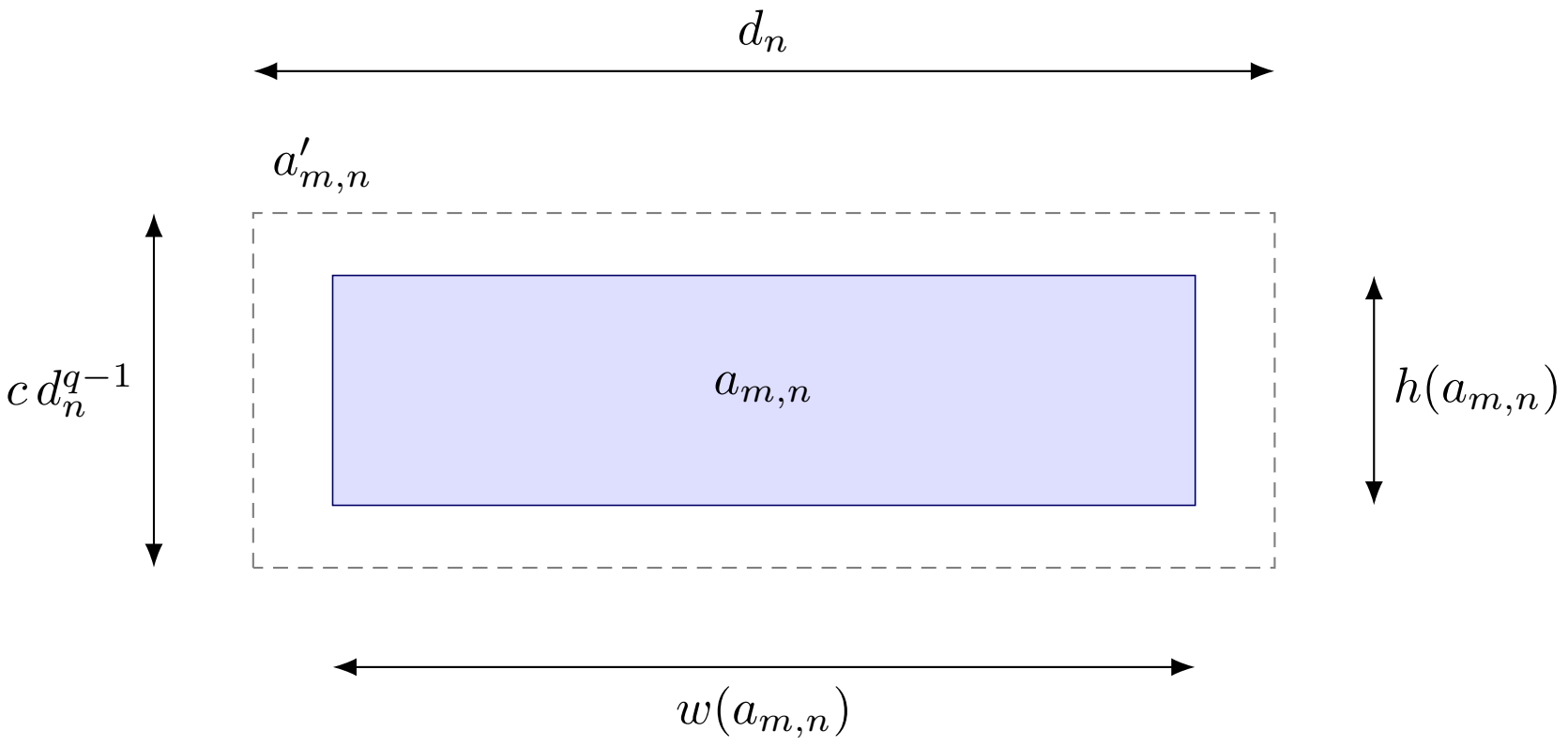
\begin{tikzpicture}[
    x=2cm, y=2cm, font=\small, >=Latex,
    hole/.style={draw=blue!40!black,fill=blue!13,line width=0.3pt}
]
\draw[densely dashed,gray] (0,0) rectangle (3.6,1.25);
\path[hole] (.28,.22) rectangle (3.32,1.03);
\node at (1.8,.625) {$a_{m,n}$};
\node[above right] at (0,1.25) {$a'_{m,n}$};

\draw[<->] (0,1.75) -- node[above] {$d_n$} (3.6,1.75);
\draw[<->] (-.35,0) -- node[left] {$c\,d_n^{q-1}$} (-.35,1.25);
\draw[<->] (.28,-.35) -- node[below] {$w(a_{m,n})$} (3.32,-.35);
\draw[<->] (3.95,.22) -- node[right] {$h(a_{m,n})$} (3.95,1.03);
\end{tikzpicture}

Similarly, given $1 \leq N \leq N_n$, let 
$$
b'_{N,n}:=[M_nd_n-D_n,M_n d_n]\times [(N-1)cD_n^{q-1},NcD_n^{q-1}], 
$$ 
and let $b_{N,n}\subsetneq \operatorname{int}(b'_{N,n})$ 
be a nondegenerate closed rectangle with sides parallel
to the coordinate axes such that the two rectangles have the same center, 
\begin{equation} \label{eq:bnarrow}
\frac{M_n \cdot |b'_{N,n} \setminus b_{N,n}|_2}{(c\,d_n^{q-1})^p}  
\leq \frac{1}{n^2}, 
\end{equation} 
and such that the height $h(b_{N,n})$ and width $w(b_{N,n})$ satisfy 
\begin{equation} \label{eq:bheightwidth}
h(b_{N,n})=cw(b_{N,n})^{q-1}. 
\end{equation} 

We reflect each $a'_{m,n}$ across the imaginary axis to obtain $a'_{-m,n}$. We then reflect both $a'_{m,n}$ and $a'_{-m,n}$ across the real axis to obtain $a'_{m,-n}$ and $a'_{-m,-n}$. We carry out the same process for all $a_{m,n},b'_{N,n},b_{N,n}$. Let 
\begin{eqnarray*}
\mathcal{C}_n&:=&\mathcal{A}_n \cup \mathcal{B}_n, \quad n=1,2,\ldots, \quad \text{where } \\
\mathcal{A}_n&:=& \{a_{m,l}: \, |l|=n, \, |m|=1,2,\ldots, M_n\}, \quad \text{and } \\ 
\mathcal{B}_n&:=& \{b_{N,l}: \, |l|=n, \, |N|=1,2,\ldots, N_n\}. 
\end{eqnarray*}

\begin{lemma} \label{lem:allows} 
If $a \in \mathcal{C}_n$, then $a \cap a'=\emptyset$ whenever $a'=a_0$, $a'=a_\infty$, or $a' \in \mathcal{C}_{n'}$ for some $n'=1,2,\ldots$ with $a'\neq a$. 
\end{lemma} 
\begin{proof} 
That $a \cap a_0 =\emptyset$ follows from the construction, since $a$ does not intersect the real axis. That $a \cap a_\infty =\emptyset$ follows since 
$$ 
a \subset [-M_nd_n,M_nd_n] \times [-\sigma_n,\sigma_n], 
$$
$M_nd_n<2m_nd_n=1/2$ by \eqref{eq:Mn1}, and $\sigma_n \leq 1/100<1/2$ by 
\eqref{eq:Nn}. If $a' \in \mathcal{C}_{n'}$, then $a \cap a' =\emptyset$ follows by construction; here one should observe that if $n \neq n'$, then the disjointness of $b_{N,n}$ and $b_{N',n'}$ is guaranteed by \eqref{eq:Mn2}. 
\end{proof}

Lemma \ref{lem:allows} allows us to define $\Omega$ as the subdomain of $\mathbb C$ by 
$$\Omega
=
Q\setminus
\left(
a_0\cup
\bigcup_{n=1}^{\infty}\bigcup_{a\in\mathcal C_n}a
\right), $$
for which the complementary components are exactly
$$ 
\mathcal{C}(\Omega)=\{a_0, a_\infty\}\cup \bigcup_{n=1}^\infty \mathcal{C}_n. 
$$


\subsection{Proof of Theorem \ref{thm:kuusto}: Estimates on $\Omega$}
Let $\Gamma_1$ be the family of paths joining $\xi'_1$ and $\xi'_3$ in $\hat{\Omega} \setminus \{a_\infty\}$ as before. For convenience let
$$S:=\sum_{n=1}^{\infty}\sum_{a\in\mathcal C_n}w(a)^q,
\quad
E_*:=|\Omega|_2+S.$$
Since, by \eqref{eq:aheightwidth} and \eqref{eq:bheightwidth}, each rectangular hole has area 
$$
    |a|_2=h(a)w(a)=\frac{q}{p}w(a)^q
\quad\text{for every }a\in\mathcal{C}_n,
$$
and the slit $a_0$ has area zero, it follows that
\begin{equation}\label{eq:area-identity}
    |\Omega|_2+cS=|Q|_2=1.
\end{equation}
Therefore,
$$E_*=1+\left(1-\frac qp\right)S.$$ 

The next lemma is proved with the same method as Proposition \ref{prop:grötzsch}. 

\begin{lemma} \label{lem:lowm1}
We have 
$$
M_1(p,q):=\modu_{p,q}(\Gamma_1)\ge E_*. 
$$
\end{lemma} 

\begin{proof}
Let $g:\hat \Omega \to [0,\infty]$ be admissible for $\Gamma_1$,  
$$
I_t:=\{x+iy: \nicefrac{-1}{2} < x <\nicefrac{1}{2}, \, y=t\} \quad \text{and} \quad \hat{I}_t:=\pi_\Omega(I_t) \in \Gamma_1. 
$$ 
Then every $\nicefrac{-1}{2} < t < \nicefrac{1}{2}$, $t \neq 0$, satisfies 
$$
1 \leq \int_{I_t \cap \Omega} g(x+it) \, dx + \sum_{n=1}^\infty \sum_{a \in \mathcal{C}_n}  \chi_{\hat{I}_t}(a) g(a).   
$$
If we denote the height of $a$ by $h(a)$, then Fubini's theorem yields 
\begin{equation}\label{eq:I(g)}
    1 \leq \int_\Omega g \, dA + \sum_{n=1}^\infty \sum_{a \in \mathcal{C}_n}h(a) g(a)=:I.
\end{equation}

We may assume that $\hat E_{p,q}(g,\hat\Omega)<\infty$,
since otherwise the desired estimate is immediate.
As in \eqref{eq:grotzsch-pointwise}, convexity gives
$$
g(z)^p\geq pg(z)-(p-1)
\quad \text{and} \quad
g(a)^q\geq ph(a)g(a)
-(q-1)\left(\frac{ph(a)}{q}\right)^{q'}
$$
for $z\in\Omega$ and $a\in\mathcal C_n$, respectively.
Integrating and summing these inequalities, while retaining
the contribution of $a_0$, gives
\begin{align*}
\widehat E_{p,q}(g,\widehat\Omega)
&\geq pI-(p-1)|\Omega|_2\\
&\quad-(q-1)\left(\frac pq\right)^{q'}
 \sum_{n=1}^{\infty}\sum_{a\in\mathcal C_n}h(a)^{q'}
 +g(a_0)^q.
\end{align*}
We now use \eqref{eq:aheightwidth} and
\eqref{eq:bheightwidth} to obtain
$$
\left(\frac pq\right)^{q'}
\sum_{n=1}^{\infty}\sum_{a\in\mathcal C_n}h(a)^{q'}
=
\sum_{n=1}^{\infty}\sum_{a\in\mathcal C_n}w(a)^q
=S<\infty,
$$
where finiteness follows from \eqref{eq:area-identity}.
In particular, the preceding inequality implies that $I<\infty$.
Therefore, using $c=q/p$, \eqref{eq:area-identity},
and \eqref{eq:I(g)}, we obtain
\begin{align*}
\hat E_{p,q}(g,\hat\Omega)
&\geq pI-(p-1)|\Omega|_2-(q-1)S+g(a_0)^q\\
&=E_*+p(I-1)+g(a_0)^q \geq E_*.
\end{align*}
Taking the infimum over all admissible functions $g$ completes the proof. 
\end{proof} 


Now let $\rho_0:\hat{\Omega} \to [0,\infty]$, 
\begin{eqnarray*} 
\rho_0(a)= \left\{ \begin{array}{ll} 
1, & a \in \Omega, \\ 
w(a), & a \in \mathcal{C}_n,  \\ 
0, & a=a_0 \text{ or } a_\infty. 
\end{array}\right.  
\end{eqnarray*} 

We calculate its energy
\begin{align}
\label{eq:rho_0-energy}
\hat E_{p,q}(\rho_0,\hat\Omega)
=\int_\Omega\rho_0^p\,dA
  +\sum_{a\in\mathcal{C}(\Omega)}\rho_0(a)^q
&=|\Omega|_2
  +\sum_{n=1}^{\infty}\sum_{a\in\mathcal{C}_n}w(a)^q =E_*. 
\end{align}

\begin{proposition} \label{prop:modurho0}
The function $\rho_0$ is weakly $(p,q)$-admissible for $\Gamma_1$, and 
\begin{equation} \label{eq:golf}
M_1(p,q)= \hat E_{p,q}(\rho_0,\hat \Omega)=E_*.  
\end{equation}
\end{proposition}

The proof is based on the following. Let $\Gamma_e$ be the family of paths $\gamma:(\alpha,\beta] \to \hat \Omega \setminus \{a_\infty\}$ that join $J$ and $a_0$; 
precisely, we require that $\gamma(\beta)=a_0$ and that the limit $\lim_{t \to \alpha^+} \gamma(t) \in J$ exists in $\mathbb C$. 

\begin{proposition} \label{prop:hiddenslit} 
We have $\modu_{p,q} (\Gamma_e)=0$. 
\end{proposition}

We postpone the proof of Proposition \ref{prop:hiddenslit} until Section  \ref{sec:hiddenslit1}, and first apply it to prove Proposition \ref{prop:modurho0} and Theorem \ref{thm:example}. 

\begin{proof}[Proof of Proposition \ref{prop:modurho0}]
Let $\gamma \in \Gamma_1$. By Proposition \ref{prop:hiddenslit}, we may assume that $\gamma$ does not pass through $a_0$. By the triangle inequality, 
we have 
$$
1 \leq \mathcal{H}^1(|\gamma| \cap \Omega) + \sum_{a \in \mathcal{C}(\gamma)} w(a) \leq \int_{\gamma} \rho_0 \,ds + \sum_{a \in \mathcal{C}(\gamma)} \rho_0(a). 
$$ 
Thus, $\rho_0$ is weakly $(p,q)$-admissible for $\Gamma_1$. By \eqref{eq:rho_0-energy}, $M_1(p,q)\leq E_*$. The reverse inequality follows from Lemma \ref{lem:lowm1},
proving \eqref{eq:golf}.
\end{proof}

\begin{proof}[Proof of Theorem \ref{thm:example}]
By Lemma \ref{lem:lowm1} and Proposition \ref{prop:modurho0},  $\rho_0$ is the (unique) weak minimizer for $\modu_{p,q}(\Gamma_1)$. The corresponding $p$-harmonic function in Theorem \ref{thm:uexistence} is $u(x+iy)=x+1/2$, hence $\osc u(a_0)=1/2$. We have proved that Theorem \ref{thm:example} follows from Proposition \ref{prop:hiddenslit}. 
\end{proof}

\subsection{Proof of Proposition \ref{prop:hiddenslit}: Construction of admissible function} \label{sec:hiddenslit1}
The proposition follows from the definition of the $(p,q)$-modulus if we can find a Borel function $g:\hat{\Omega} \to [0,\infty]$ such that 
\begin{equation} \label{eq:genergy}
\hat E_{p,q}(g,\hat \Omega)=\int_{\Omega} g^p \, dA + \sum_{a \in \mathcal{C}(\Omega)} g(a)^q < \infty, 
\end{equation} 
and such that for every $\gamma \in \Gamma_e$ we have 
\begin{equation} \label{eq:ginfty}
\hat \ell(g,\gamma)=\int_{\gamma} g \, ds
+ \sum_{a \in \mathcal{C}(\gamma)} g(a)
= \infty. 
\end{equation} 
Note that if 
$a_{m,n} \in \mathcal{A}_n$ and $b_{N,n} \in \mathcal{B}_n$, then 
$$ 
A_{m,n} :=a'_{m,n} \setminus a_{m,n} \subset \Omega \quad 
\text{and} \quad A_{N,n}:=b'_{N,n} \setminus b_{N,n} \subset \Omega. 
$$ 
Let 
\begin{eqnarray} \begin{aligned}
g(a) :=& \sum_{n=1}^\infty \Big(\varphi_n(a) + \phi_n(a)\Big), \quad \text{where} \quad 
\varphi_n(a):=\frac{\chi_{\mathcal{C}_n}(a)}{n+n_0}, \quad \text{and}\\  
\phi_n(a):=&
\sum_{a_{m,n} \in \mathcal{A}_n}
 \frac{\chi_{A_{m,n}}(a)}{cd_n^{q-1}}+\sum_{b_{N,n} \in \mathcal{B}_n}\frac{\chi_{A_{N,n}}(a)}{cd_n^{q-1}}. 
\end{aligned} \label{eq:gdef}
\end{eqnarray} 
We now prove \eqref{eq:genergy}. First, we have  
\begin{equation} \label{eq:cardi}
\operatorname{card} \mathcal{C}_n = 4(M_n+N_n) \leq 8M_n \leq 16m_n \leq 100(n+n_0)^{q/2}
\end{equation}
by \eqref{eq:Mn1}, and thus 

\begin{align}
\nonumber\sum_{a\in\mathcal C(\Omega)}g(a)^q=
\sum_{n=1}^{\infty}
\sum_{a\in\mathcal C_n}\varphi_n(a)^q
&=
\sum_{n=1}^{\infty}
\frac{\operatorname{card}\mathcal C_n}{(n+n_0)^q}\\
&\le
100\sum_{n=1}^{\infty}(n+n_0)^{-q/2}
<\infty.\label{eq:varphi}
\end{align}
The convergence uses $q>2$. Secondly,
\begin{align}
\nonumber \int_\Omega g^p\,dA=\int_\Omega\sum_{n=1}^{\infty}\phi_n^p\,dA
&\le
\sum_{n=1}^{\infty}
\frac{4M_n+4N_n}{M_n n^2}\\
&\le8\sum_{n=1}^{\infty}\frac1{n^2}<\infty.\label{eq:phi}
\end{align}
by \eqref{eq:anarrow}, \eqref{eq:bnarrow}, and \eqref{eq:cardi}; recall that the interiors of the sets $A_{m,n},A_{N,n}$ are disjoint. The desired estimate \eqref{eq:genergy} follows by combining \eqref{eq:varphi} and \eqref{eq:phi}. 

\subsection{Proof of Proposition \ref{prop:hiddenslit}: Admissibility} 
It remains to prove that the function $g$ defined in \eqref{eq:gdef} satisfies the admissibility condition \eqref{eq:ginfty}. 

Given $n=1,2,\ldots$, let 
\begin{eqnarray*}
C_n &:=& Q_n \setminus Q'_n, \quad \text{where } \\
Q_n &:=&[-M_nd_n,M_nd_n]\times [-\sigma_n,\sigma_n] \quad \text{and} \\ 
Q'_n &:=&(-(M_nd_n-D_n),M_nd_n-D_n)\times(-\sigma_{n+1},\sigma_{n+1}). 
\end{eqnarray*}
Note that $C_n$ is a ring that separates $J$ and $a_0$ in $\mathbb C$. Moreover, the rings $C_n$ are pairwise disjoint, and 
$$ 
C_n= \left(\bigcup\{a'_{m,n}: \, a_{m,n} \in \mathcal{A}_n\} \right) 
\cup 
\left(\bigcup\{b'_{N,n}: \, b_{N,n} \in \mathcal{B}_n\}\right). 
$$
We denote the outer and inner boundary curves of $C_n$ by $J_n^o$ and $J_n^i$, respectively.  

\begin{lemma} \label{lem:lengthlemma}
If $\lambda:[t_n,s_n] \to C_n \cap \Omega$, $n=1,2,\ldots$, is a path for which $\lambda(t_n) \in J_n^o$ and $\lambda(s_n) \in J_n^i$, then $\ell(\lambda) \geq cd_n^{q-1}$. 
\end{lemma}
\begin{proof} 
If $\lambda(t_n)$ lies in one of the horizontal segments of $J_n^o$, 
then the absolute value of the imaginary part of $\gamma(t_n)-\gamma(s_n)$
is at least $cd_n^{q-1}$. On the other hand, if $\lambda(t_n)$ lies in one of the vertical segments of $J_n^o$, then the absolute value of the real part of $\gamma(t_n)-\gamma(s_n)$ is at least $D_n \geq d_n/2 \geq cd_n^{q-1}$; here  the inequalities follow from \eqref{eq:Mn1} and \eqref{eq:Sn}. The proof is complete. 
\end{proof}

We fix a path $\gamma:(\alpha,\beta] \to \hat \Omega \setminus \{a_\infty\}$ in $\Gamma_e$. Given $n=1,2,\ldots$, $\gamma$ enters and exits $\hat C_n:=\pi_\Omega(C_n)$ 
since $C_n$ separates $J$ and $a_0$ in $\mathbb C$. Let $\alpha<t_n<\beta$ be the largest number such that $\gamma(t_n) \in J_n^o$, and $\alpha <s_n < \beta$ be the smallest number such that $s_n>t_n$ and $\gamma(s_n) \in J_n^i$. We denote the restriction of $\gamma$ to $[t_n,s_n]$ by $\gamma_n$. 

Next, let 
$$D(\gamma):=\{n \in \mathbb{N}: \, |\gamma| \cap \mathcal{C}_n= \emptyset \}, 
$$
and denote by $\Gamma_d$ the family of those $\gamma \in \Gamma_e$ for which $D(\gamma)$ is finite. Then the definition \eqref{eq:gdef} of $g$ shows that 
\begin{equation} \label{eq:gammad}
\hat \ell(g,\gamma) \geq \sum_{a \in \mathcal{C}(\gamma)} \sum_{n=1}^\infty \varphi_n(a) \geq 
\sum_{n \in \mathbb{N} \setminus D(\gamma)} \frac{1}{n+n_0} = \infty 
\quad \text{for all } \gamma \in \Gamma_d. 
\end{equation}
On the other hand, if $\gamma \in \Gamma_e \setminus \Gamma_d$, then Lemma \ref{lem:lengthlemma} and \eqref{eq:gdef} show that
\begin{equation} \label{eq:butall}
\hat \ell(g,\gamma) \geq \sum_{n \in D(\gamma)} \int_{\gamma_n}  \phi_n \, ds \geq
\sum_{n\in D(\gamma)}
\frac{\ell(\gamma_n)}{c\,d_n^{q-1}}\geq \sum_{n \in D(\gamma)} 1 =\infty. 
\end{equation} 
Combining \eqref{eq:gammad} and \eqref{eq:butall} yields \eqref{eq:ginfty}. 
The proof of Proposition \ref{prop:hiddenslit} is complete.

\section{Oscillation of $u$: Counterexample for $1<p<2$, $1<q<\infty$}\label{sec:bad-1}

In this section, we prove Theorem~\ref{thm:example-smallp}, which we restate for convenience. 

\begin{theorem}\label{thm:example-smallp'}
Let $1<p<2$ and $1<q<\infty$. There exist $L>0$ and a domain
$\Omega\subset \mathbb C$ for which $\mathcal{C}(\Omega)$ is countable and $\hatc\setminus a_\infty=(-L,L)^2$, such that if $\xi_1=\{-L\}\times[-L,L]$ and $\xi_3=\{L\}\times[-L,L]$, then 
\begin{itemize}
\item[(i)] $\rho_0(a_0)=0$, where
$a_0:=\{0\}\in\mathcal{C}(\Omega)$, and
\item[(ii)] the function $u$ in Theorem~\ref{thm:uexistence}
satisfies $\osc u(a_0)\geq 1/2$.
\end{itemize}
In particular, the oscillation identity~\eqref{eq:osc}
is not valid at $a_0$.
\end{theorem}

The rest of this section is devoted to the proof of Theorem \ref{thm:example-smallp'}. Fix $1<p<2$, $1<q<\infty$, and $\kappa=1/8$. We first carry out the construction of $\Omega$ with arbitrary parameters satisfying the restrictions below, and later specify their final values.

\subsection{Preliminary construction of $\Omega$}
Let $L>0$ to be specified later, and define
$$
Q:=(-L,L)^2, \quad J=\partial Q,
\quad r_n:=4^{-n}L,\quad n=0,1,\ldots.
$$
Given $n=0,1,\ldots$, choose $0<\varepsilon_n<r_n/100$, to be specified later. For $n\geq 1$ define
$$
a_n^+:=[r_n+\varepsilon_n,r_{n-1}-\varepsilon_{n-1}]
       \times[-\kappa r_n,\kappa r_n] \quad \text{ and }\quad a_n^-:=-a_n^+. 
$$ 
Moreover let $a_0:=\{0\}$, $a_\infty:=\hatc\setminus Q$, and
$$
\Omega:=Q\setminus\left(a_0\cup
             \bigcup_{n=1}^{\infty}(a_n^+\cup a_n^-)\right).
$$
It is clear that $\Omega$ is a domain and
$$
\mathcal C(\Omega)=\{a_0,a_\infty\}
                  \cup\{a_n^+,a_n^-:n\geq1\}.
$$

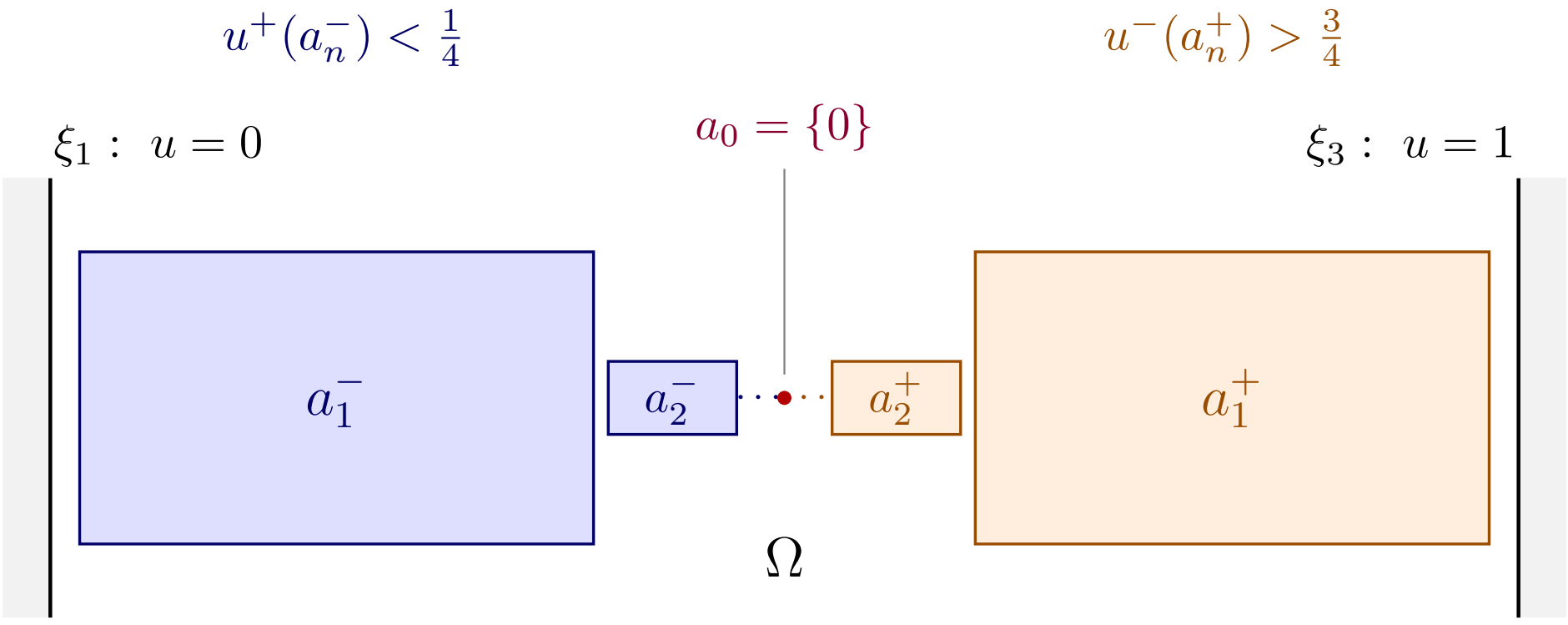
\begin{figure}[htbp]
\centering
\resizebox{0.98\linewidth}{!}{%
\begin{tikzpicture}[
    x=5.5cm, y=35cm, font=\small,
    leftHole/.style={
        draw=blue!40!black,
        fill=blue!13,
        line width=0.6pt
    },
    rightHole/.style={
        draw=orange!60!black,
        fill=orange!13,
        line width=0.6pt
    }
]

\fill[gray!10]
    (-1.065,-.047) rectangle (-1,.047);
\fill[gray!10]
    (1,-.047) rectangle (1.065,.047);

\draw[thick] (-1,-.047)--(-1,.047);
\draw[thick] (1,-.047)--(1,.047);

\foreach \j in {1,2}{
    \pgfmathsetmacro{\rnow}{pow(4,-\j)}
    \pgfmathsetmacro{\rprev}{pow(4,1-\j)}
    \pgfmathsetmacro{\holeleft}{1.04*\rnow}
    \pgfmathsetmacro{\holeright}{.96*\rprev}
    \pgfmathsetmacro{\halfheight}{.125*\rnow}

    \path[rightHole]
        (\holeleft,-\halfheight)
        rectangle
        (\holeright,\halfheight);

    \path[leftHole]
        (-\holeright,-\halfheight)
        rectangle
        (-\holeleft,\halfheight);
}

\node[font=\large,text=blue!40!black]
    at (-.61,0) {$a_1^-$};
\node[font=\large,text=orange!60!black]
    at (.61,0) {$a_1^+$};

\node[text=blue!40!black]
    at (-.1525,0) {$a_2^-$};
\node[text=orange!60!black]
    at (.1525,0) {$a_2^+$};

\node[font=\scriptsize,text=blue!40!black]
    at (-.031,0) {$\cdots$};
\node[font=\scriptsize,text=orange!60!black]
    at (.031,0) {$\cdots$};

\fill[red!70!black]
    (0,0) circle[radius=1.5pt];

\draw[gray] (0,.005)--(0,.049);
\node[text=purple!70!black,above]
    at (0,.049) {$a_0=\{0\}$};

\node[anchor=west]
    at (-1.02,.054) {$\xi_1:\ u=0$};
\node[anchor=east]
    at (1.02,.054) {$\xi_3:\ u=1$};

\node[text=blue!40!black]
    at (-.60,.077) {$u^+(a_n^-)<\tfrac14$};
\node[text=orange!60!black]
    at (.60,.077) {$u^-(a_n^+)>\tfrac34$};

\node[font=\large] at (0,-.034) {$\Omega$};

\end{tikzpicture}%
}
\caption{The first two rectangles in each of the two chains
of rectangular complementary components converging to
$a_0=\{0\}$.}
\label{fig:smallp-domain}
\end{figure}

Let $\xi_1,\xi_3\subset J$ be the vertical segments, and let $\Gamma_1$ be as before. Then the family of paths $\gamma \in \Gamma_1$ for which $a_0\in \mathcal{C}(\gamma)$, denoted by $\Gamma_e$, is $(p,q)$-exceptional.

\begin{lemma} \label{lem:transboundary-modulus-zero-curves-passing-through-a_0}
We have 
\[
    \modu_{p,q} (\Gamma_e)=0.
\]
\end{lemma}

\begin{proof}
Write $R(x+iy):=\max\{|x|,|y|\}$, and define a Borel function $g:\hat\Omega\to[0,\infty]$ by
$$
g(z)=\frac1{R(z)}\quad(z\in\Omega),
\quad
g(a_n^\pm)=\frac1n,
\quad
g(a_0)=g(a_\infty)=0.
$$
Then
\begin{eqnarray} \label{eq:napula}
\begin{aligned}
\hat E_{p,q}(g,\hat\Omega)
&\leq 8\int_0^L r^{1-p}\,dr
       +2\sum_{n=1}^{\infty}\frac1{n^q}\\
&=\frac{8L^{2-p}}{2-p}
       +2\sum_{n=1}^{\infty}\frac1{n^q}<\infty.
\end{aligned}
\end{eqnarray}
Let $\gamma\in\Gamma_e$. Then $\gamma$ crosses all square annuli 
$$
A_n:=\{z:r_n< R(z) < r_{n-1}\}. 
$$
The only complementary components in $A_n$ are $a_n^+$ and
$a_n^-$. So, there are two cases to consider, either $\gamma$ visits one or both $a_n^\pm$ or $\gamma$ avoids both $a_n^\pm$. In the first case, the discrete contribution to $\hat\ell(g,\gamma)$ is at least $1/n$. In the second case, $\gamma$ contains a subcurve in $A_n \cap \Omega$ whose $g$-length is at least
$$
\frac{r_{n-1}-r_n}{r_{n-1}}=\frac34.
$$ 
We conclude that  
\begin{equation} \label{eq:napula2}
\hat\ell(g,\gamma)\geq\sum_{n=2}^{\infty}\frac1n=\infty.
\end{equation} 
The claim follows from \eqref{eq:napula} and \eqref{eq:napula2}.
\end{proof}

\subsection{Energy comparison}
Let $\rho_0$ be the weak minimizer of $\Gamma_1$ and let $u$ be as in Theorem \ref{thm:uexistence}. We introduce an energy on $\Omega$, which we use below to estimate the oscillation of $u$.

For a bounded function $v\in W^{1,p}(\Omega)\cap C(\Omega)$ with continuous boundary extensions $0$ on $\xi'_1$ and $1$ on $\xi'_3$, define
\begin{equation} \label{eq:efvii}
\mathcal F(v):=\int_\Omega|\nabla v|^p\,dA+
\sum_{n=1}^{\infty}
\left((\osc v(a_n^+))^q+(\osc v(a_n^-))^q\right).
\end{equation}

Note that the component $a_0=\{0\}$ does not appear in \eqref{eq:efvii}. In particular, $\mathcal F(v)$ is different from the energy $\hat E_{p,q}(|\nabla v|,\hat \Omega)$ used to define the capacity $\capa_{p,q}$ in Section \ref{sec:capacity}. If $\mathcal F(v)<\infty$, then in view of Lemma \ref{lem:transboundary-modulus-zero-curves-passing-through-a_0} one can apply the proof of the first claim \eqref{eq:capamoduhalf} of Theorem \ref{thm:capacity} to paths in $\Gamma_1\setminus \Gamma_e$, to prove that the function 
$$
\rho_v(z)=|\nabla v(z)|\quad(z\in\Omega),
\quad
\rho_v(a_n^\pm)=\osc v(a_n^\pm),
\quad
\rho_v(a_0)=\rho_v(a_\infty)=0,
$$
is weakly $(p,q)$-admissible for $\Gamma_1$. Therefore, every $v$ in \eqref{eq:efvii} satisfies 
\begin{equation}\label{eq:modulus-is-less-than-competitor}
M_1(p,q):=\modu_{p,q}(\Gamma_1)\leq\mathcal F(v). 
\end{equation} 

Next, we choose a comparison function $\chi:\mathbb C\setminus\{0\}\to[0,1]$ that provides a low-energy competitor for $M_1(p,q)$. Define in polar coordinates a smooth function $\chi$ so that $\chi(\lambda z)=\chi(z)$, $\lambda>0$,
$$
\chi(x+iy)=1\quad\text{if }x\geq|y|,
\quad
\chi(x+iy)=0\quad\text{if }-x\geq|y|,
$$
and $|\nabla\chi(z)|\leq C/R(z)$, where $C:=1000$. Then the function $\chi$ satisfies
$$\osc \chi(a_n^\pm)=0,\quad \chi|_{\xi_1}\equiv 0, \quad \text{and} \quad \chi|_{\xi_3}\equiv 1.$$
Consequently, \eqref{eq:modulus-is-less-than-competitor} gives 
\begin{equation}\label{eq:modulus-competitor}
    M_1(p,q)\leq \mathcal F(\chi) 
=\int_\Omega|\nabla\chi|^p\,dA
\leq B_pL^{2-p},
\quad B_p=\frac{8C^p}{2-p}.
\end{equation}

As a consequence, we obtain an upper bound for $\mathcal F(u)$.
\begin{lemma} \label{lem:bound-for-F(u)}
We have $$\mathcal F(u) \leq B_pL^{2-p}.$$
\end{lemma}
 
\begin{proof}

Since $\modu_{p,q}(\Gamma_e)=0$ by Lemma \ref{lem:transboundary-modulus-zero-curves-passing-through-a_0}, replacing
$\rho_0(a_0)$ by zero preserves weak $(p,q)$-admissibility. Therefore, minimality gives $\rho_0(a_0)=0$.

Moreover, by Theorem \ref{thm:isolated}, we have 
\begin{equation}\label{eq:osc-at-rectangles}
\osc u(a_n^\pm)=\rho_0(a_n^\pm)\quad(n\geq1)
\end{equation}
for every rectangular component $a_n^\pm$. Therefore, \eqref{eq:modulus-competitor} shows that
\[
\mathcal F(u) = \hat E_{p,q}(\rho_0,\hat\Omega) = M_1(p,q) \leq B_pL^{2-p}.
\]

\end{proof}

\subsection{Uniform tail estimates}

Lemma \ref{lem:bound-for-F(u)} allows us to estimate the oscillation of $u$ at $a_1^\pm$ efficiently. However, we need the following bound to deal with the oscillation of $u$ at $a_n^\pm$ for $n\geq 2$.

\begin{proposition} \label{prop:discrete-rho_0-bound}
We have
\[
\sum_{j=1}^\infty \rho_0(a_j^\pm) \le K_{p,q}L^\alpha,
\]
where $\alpha=\frac{2-p}{q}>0$ and $K_{p,q}>0$ depend only on $p$ and $q$.
\end{proposition}

In order to prove Proposition \ref{prop:discrete-rho_0-bound}, we construct a function $v$ whose energy we can estimate.

Given $a \in \mathcal C(\Omega)$ and $\phi:\Omega \to \mathbb R$, denote
\begin{equation} \label{eq:phibar}
\bar \phi(a):=[\phi^-(a),\phi^+(a)],
\end{equation}
where $\phi^+(a):=\limsup_{z\in \Omega, z \to a} \phi(z)$ and $\phi^-(a):=\liminf_{z\in \Omega, z \to a} \phi(z)$.

Fix $n\geq1$ and $c_n^\pm\in \bar u(a_n^\pm)$. Define
\begin{equation}\label{eq:c_n-inside-cluster}
C_n:=(1-\chi)c_n^-+\chi c_n^+. 
\end{equation} 
Then $0\leq C_n\leq1$, $|\nabla C_n|\leq|\nabla\chi|$, and
$C_n=c_n^\pm$ near $a_j^\pm$ for every $j\geq1$. Consequently, we have $\osc C_n(a_j^\pm)=0$ for every $j \geq 1$. Define
$$
\zeta_n(z):=
\begin{cases}
1,&R(z)\leq r_n,\\
\displaystyle\frac{r_{n-1}-R(z)}{r_{n-1}-r_n},
   &r_n<R(z)<r_{n-1},\\
0,&R(z)\geq r_{n-1}, 
\end{cases}
$$
and 
$$
v:=(1-\eta_n)u+\eta_n C_n, \quad \text{where} \quad \eta_n:=\zeta_n^p. 
$$

\begin{lemma} \label{lem:venergy}
We have 
\[
\mathcal F(v)
\leq\int_\Omega(1-\eta_n)\rho_0^p\,dA
   +A_pr_{n-1}^{2-p}
   +\sum_{j=1}^{n}
        \left(\rho_0(a_j^+)^q+\rho_0(a_j^-)^q\right),
\]
where
\[
A_p=2^{p-1}\left(B_p+
             \frac{15}{4}p^p\left(\frac43\right)^p\right).
\]
\end{lemma}

\begin{proof} 

We begin by estimating the discrete part of $\mathcal F(v)$ considering three cases. 
\begin{itemize}
    \item[(i)] For $j<n$, $a_j^\pm \subset \{R(z)> r_{n-1}\}$ so $v=u$ near $a_j^\pm$. Hence $\osc v(a_j^\pm)=\osc u(a_j^\pm)=\rho_0(a_j^\pm)$. 
    \item[(ii)] For $j>n$, $a_j^{\pm}\subset \{R(z)<r_n\}$,  so $v=C_n$ near $a_j^\pm$. Hence $\osc v(a_j^\pm)=0$.
    \item[(iii)] For $j=n$, by \eqref{eq:c_n-inside-cluster} and $0\le\eta_n(z)\le 1$, every value in $\bar v(a_n^\pm)$ is a convex combination of $c_n^\pm$ and a value in $\bar u(a_n^\pm)$. Thus, we have 
     $$
\osc v(a_n^\pm)\leq\osc u(a_n^\pm)=\rho_0(a_n^\pm).
$$
\end{itemize}

We conclude that
\[
\sum_{j=1}^{\infty}
\left((\osc v(a_n^+))^q+(\osc v(a_n^-))^q\right) \leq \sum_{j=1}^n \left(\rho_0(a_j^+)^q+\rho_0(a_j^-)^q\right).
\]

Next, we estimate the continuous part of $\mathcal F(v)$.

When $\eta_n>0$, convexity and inequality $|C_n-u|\leq1$ give
\begin{align*}
    |\nabla v|^p
&\leq(1-\eta_n)|\nabla u|^p
 +\eta_n\left|\nabla C_n+
                  (C_n-u)\frac{\nabla\eta_n}{\eta_n}\right|^p\\
&\leq(1-\eta_n)|\nabla u|^p
 +2^{p-1}\left(\eta_n|\nabla C_n|^p
              +\eta_n^{1-p}|\nabla\eta_n|^p\right).
\end{align*}
The choice $\eta_n=\zeta_n^p$ ensures that
$$
\eta_n^{1-p}|\nabla\eta_n|^p=p^p|\nabla\zeta_n|^p
$$
almost everywhere on $\{\eta_n>0\}$. Moreover,
$$
\int_\Omega\eta_n|\nabla C_n|^p\,dA
\leq B_pr_{n-1}^{2-p}
\quad \text{ and } \quad
\int_\Omega|\nabla\zeta_n|^p\,dA
\leq\frac{15}{4}\left(\frac43\right)^p r_{n-1}^{2-p}. 
$$
Since on $\{\eta=0\}$ we have $\nabla v=\nabla u$ almost everywhere, we conclude that
\[
\int_\Omega |\nabla v|^p \, dA \leq \int_\Omega(1-\eta_n)\rho_0^p\,dA + 2^{p-1} \left( B_pr^{2-p}_{n-1} + p^p \frac{15}{4} \left(\frac43\right)^p r_{n-1}^{2-p} \right).
\]
The claim follows. 
\end{proof}

Now we are ready to prove Proposition \ref{prop:discrete-rho_0-bound}.
\begin{proof}
On one hand, we have
$$
\rho_0(a_1^\pm)\leq B_p^{1/q}L^\alpha
$$
by Lemma \ref{lem:bound-for-F(u)}.

On the other hand, for $n\geq 1$, we have
\[
\int_\Omega \eta_n \rho_0^p \, dA + \hat E_{p,q}(\rho_0,\hat\Omega) \leq \int_\Omega \rho_0^p \, dA + A_pr^{2-p}_{n-1} + \sum_{j=1}^{n}
        \left(\rho_0(a_j^+)^q+\rho_0(a_j^-)^q\right)
\]
by \eqref{eq:modulus-is-less-than-competitor} and Lemma \ref{lem:venergy}. It follows that, for $n\geq 1$, we have
$$
\int_\Omega\eta_n\rho_0^p\,dA
 +\sum_{j>n}\left(\rho_0(a_j^+)^q+\rho_0(a_j^-)^q\right)
\leq A_pr_{n-1}^{2-p}.
$$
We obtain, for $j\geq 2$,
\[
\rho_0(a_j^\pm) \leq A_p^{1/p} r_{j-2}^\alpha.
\]

Recall that $r_j=4^{-j}L$, $j\ge 0$. Summing the geometric series separately for each sign yields
$$
\sum_{j=1}^{\infty}\rho_0(a_j^\pm)
\leq K_{p,q}L^\alpha,
\quad
K_{p,q}=B_p^{1/q}+\frac{A_p^{1/q}}{1-4^{-\alpha}}.
$$
This completes the proof.
\end{proof}

\subsection{Finalizing the construction of $\Omega$}

We now determine the parameters $L$ and $\varepsilon_n$. Firstly, we choose
$L>0$ sufficiently small so that
$$
K_{p,q}L^\alpha<\frac18; 
$$
recall that $\alpha>0$ and $K_{p,q}>0$ depend only on $p$ and $q$.

\begin{figure}[htbp]
\centering
\resizebox{0.98\linewidth}{!}{%
\begin{tikzpicture}[
    x=1cm, y=1cm, font=\small,
    >=Latex,
    hole/.style={
        draw=blue!40!black,
        fill=blue!13,
        line width=0.5pt
    }
]

\begin{scope}
    \clip (-3.5,-1.8) rectangle (3.5,1.8);

    \path[hole]
        (-12,-.40) rectangle (-.45,.40);

    \path[hole]
        (.45,-1.60) rectangle (12,1.60);
\end{scope}

\path[
    draw=green!40!black,
    fill=green!8,
    densely dashed,
    line width=0.5pt
]
    (-.45,-.40) rectangle (.45,.40);

\draw[gray,densely dashed]
    (0,.40)--(0,1.90);
\node[above] at (0,1.95) {$x=r_n$};

\draw[red!70!black,thick,->]
    (.45,.15)--(-.45,.15);

\foreach \x in {-.45,.45}{
    \filldraw[draw=red!70!black,fill=white]
        (\x,.15) circle[radius=1.8pt];
}

\node[text=green!40!black] at (0,-.18) {$S_n$};
\node[text=blue!40!black] at (-1.9,0) {$a_{n+1}^+$};
\node[text=blue!40!black] at (1.9,.85) {$a_n^+$};

\draw[<->]
    (-3.80,-.40)--
    node[left] {$2t_{n+1}$}
    (-3.80,.40);

\draw[<->]
    (3.80,-1.60)--
    node[right] {$2t_n$}
    (3.80,1.60);

\draw[<->]
    (-.45,-.73)--
    node[below] {$2\varepsilon_n$}
    (.45,-.73);


\end{tikzpicture}%
}
\caption{The rectangle $S_n$ between $a_{n+1}^+$ and $a_n^+$.
The red arrow indicates a horizontal segment across $S_n$; the open circles denote its endpoints where the one-sided limits of $u$ are taken.}
\label{fig:smallp-gap}
\end{figure}
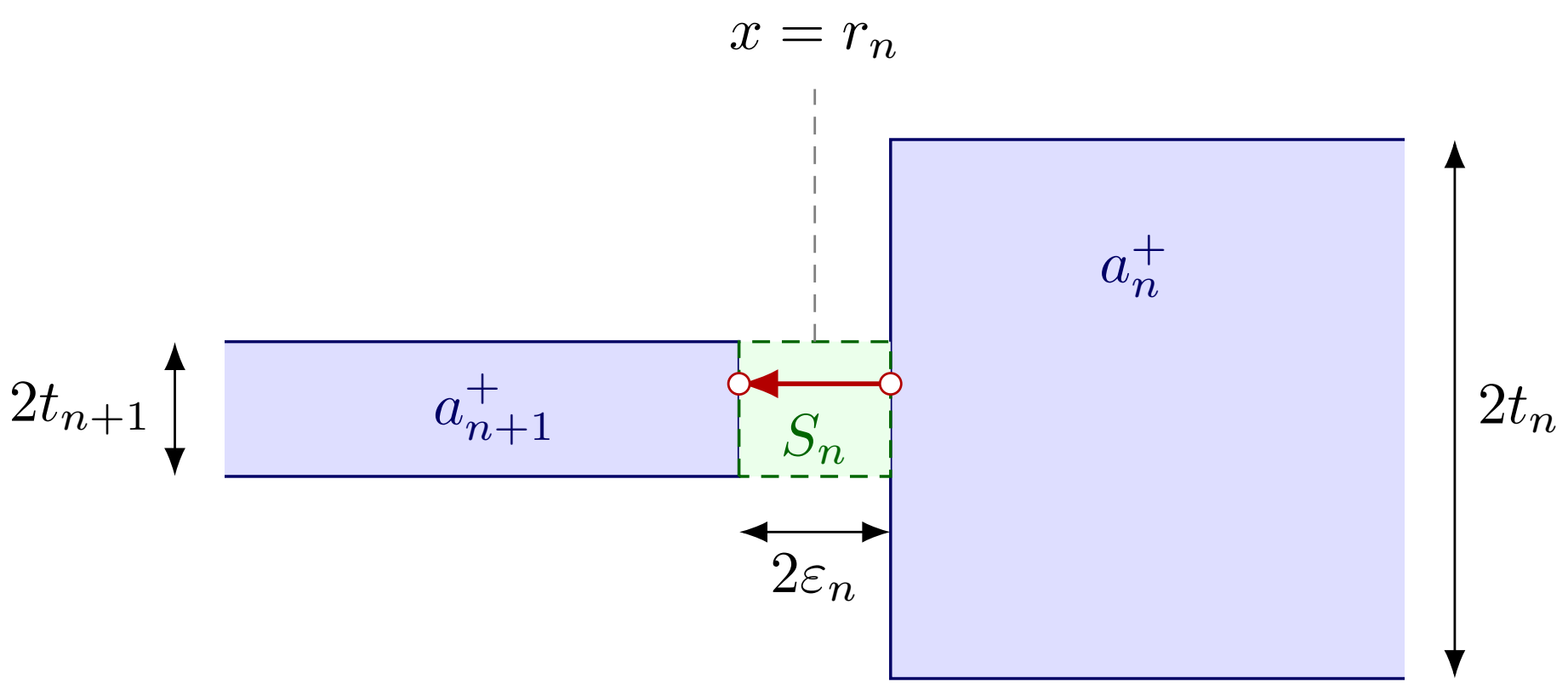

It remains to consider $\varepsilon_n$. Let $t_n:=\kappa r_n$, 
$$
\begin{aligned}
S_0&=(L-\varepsilon_0,L)\times(-t_1,t_1) \subset \Omega, \quad \text{ and}\\
S_n&=(r_n-\varepsilon_n,r_n+\varepsilon_n)
                  \times(-t_{n+1},t_{n+1}) \subset \Omega,\quad n\geq1.
\end{aligned}
$$
Observe that $S_n$, $n\geq 1$,
are rectangles between $a_{n+1}^+$ and $a_n^+$; see Figure \ref{fig:smallp-gap}. 

We claim that $\varepsilon_n>0$ can be chosen so that each rectangle $S_n$ contains a horizontal segment (see Figure~\ref{fig:smallp-gap}) of $\rho_0$-length at most $\delta_n:=8^{-2-n}$.

By the ACL property of $u$ and Fubini's theorem, in the rectangles $S_n$ of width $w_n$ and height $2t_{n+1}$, there exists a horizontal segment $I(S_n)$ along which $u$ extends absolutely continuously to the endpoints and
$$
\int_{I(S_n)}\rho_0^p\,ds
\leq \frac{1}{2t_{n+1}}
      \int_{S_n}\rho_0^p\,dA.
$$ 
Applying H\"older's inequality and Lemma \ref{lem:bound-for-F(u)} yields
\begin{align*}
\int_{I(S_n)}\rho_0\,ds
&\leq w_n^{(p-1)/p}      \left(\int_{I(S_n)}\rho_0^p\,ds\right)^{1/p}\\
&\leq w_n^{(p-1)/p}(2t_{n+1})^{-1/p}
      \left(\int_{S_n}\rho_0^p\,dA\right)^{1/p}\\
&\leq w_n^{(p-1)/p}(2t_{n+1})^{-1/p}
     \mathcal F(u)^{1/p}\\
&\leq 
      w_n^{(p-1)/p}(2t_{n+1})^{-1/p}
      B_p^{1/p}L^{(2-p)/p}.
\end{align*} 
Consequently, we have $\hat\ell(\rho_0,I(S_n))\leq \delta_n$ if
$$
w_n^{p-1}\leq
\frac{2t_{n+1}\delta_n^p}{B_pL^{2-p}}.
$$ 

Recall that $w_0=\varepsilon_0$ and $w_n=2\varepsilon_n$ for $n\geq 1$. 
We therefore choose
$$
0<\varepsilon_0<
\min\left\{\frac{L}{100},
\left(\frac{2t_1\delta_0^p}{B_pL^{2-p}}\right)^{1/(p-1)}
\right\}
$$
and, for $n\geq1$,
$$
0<\varepsilon_n<
\min\left\{\frac{r_n}{100},
\frac12\left(\frac{2t_{n+1}\delta_n^p}
                   {B_pL^{2-p}}\right)^{1/(p-1)}
\right\}.
$$
The same argument shows that each reflected rectangle $-S_n$ contains a horizontal segment $I(-S_n)$ so that $\hat\ell(\rho_0,I(-S_n))\leq \delta_n$. 

\subsection{Proof of Theorem \ref{thm:example-smallp'}}

Since $\rho_0(a_0)=0$ as a consequence of Lemma \ref{lem:transboundary-modulus-zero-curves-passing-through-a_0}, it suffices to show that $\osc u(a_0)\ge 1/2$.

Recall that by Theorem \ref{thm:isolated}, we have 
\begin{equation} \label{eq:kurha} 
\osc u(a_n^\pm)=u^+(a_n^\pm)-u^-(a_n^\pm)=\rho_0(a_n^\pm)
\quad(n\geq1). 
\end{equation}
Recall also that $u$ extends absolutely continuously to the endpoints of $I(S_n)$ for $n\geq 0$.

The right limit of $u$ along $I(S_0)$ is $1$, while the left limit is in $\bar u(a_1^+)$ (see \eqref{eq:phibar} for notation). By $\hat\ell(\rho_0,I(S_0))\leq \delta_0$ and \eqref{eq:kurha}, we conclude that 
$$
u^+(a_1^+)\geq1-\delta_0
\quad \text{ and } \quad
u^-(a_1^+)\geq1-\delta_0-\rho_0(a_1^+).
$$

For $n\geq1$, the left and right limits of $u$ along $I(S_n)$ 
are in $\bar u(a_{n+1}^+)$ and $\bar u(a_n^+)$, respectively, and the absolute value of their difference is at most $\delta_n$.
Therefore,
$$
u^+(a_{n+1}^+)\geq u^-(a_n^+)-\delta_n.
$$
Using \eqref{eq:kurha}, we conclude that
$$
u^-(a_{n+1}^+)
=u^+(a_{n+1}^+)-\rho_0(a_{n+1}^+)
\geq u^-(a_n^+)-\delta_n-\rho_0(a_{n+1}^+).
$$
By Proposition \ref{prop:discrete-rho_0-bound} and our choice of $L$, we have
\[
\sum_{j=1}^\infty \rho_0(a_j^\pm) < \frac{1}{8}.
\]
Thus, by $\delta_n=8^{-2-n}$, induction gives
$$
u^-(a_n^+)\geq
1-\sum_{j=1}^{n}\rho_0(a_j^+)
 -\sum_{j=0}^{n-1}\delta_j
>\frac34
\quad(n\geq1).
$$
Starting from the left boundary value $0$ and using the reflected rectangles $-S_n$ similarly gives
$$
u^+(a_n^-)\leq
\sum_{j=1}^{n}\rho_0(a_j^-)
+\sum_{j=0}^{n-1}\delta_j
<\frac14
\quad(n\geq1).
$$
It follows that 
$$
u^+(a_0)\geq\frac34
\quad \text{ and } \quad
u^-(a_0)\leq\frac14.
$$
Hence
$$
\osc u(a_0)\geq\frac12,
$$
completing the proof of Theorem \ref{thm:example-smallp'}.


\medskip 

\medskip

\textbf{Declaration of generative AI use:} During the preparation of this manuscript, the authors used ChatGPT to assist with routine computations and language editing.

\end{document}